\documentclass{amsart}

\usepackage{amsthm} %
\usepackage{amsmath} %
\usepackage{amssymb} %
\usepackage{mathtools} %
\usepackage{bm}

\usepackage{graphicx,import}
\usepackage{xspace}
\usepackage[all]{xy}
\usepackage{pinlabel}
\usepackage{enumerate}

\usepackage[margin=1.25in]{geometry}
\usepackage{tikz}
\usetikzlibrary{cd, calc,through,backgrounds, arrows}
\usetikzlibrary{decorations.pathmorphing, decorations.pathreplacing,positioning,fit}

\usepackage{hyperref}
\usepackage{theoremref}

\makeatletter

\title[Uniform lower bounds for simple closed curves]{Uniform lower bounds for simple closed curves on nonpositively curved surfaces}

\author[V. He]{Vivian He}
 \email{vivian.he@mail.utoronto.ca}
 \address{Department of Mathematics, University of Toronto, Toronto, ON, Canada}

\hypersetup{
    pdftitle={Uniform lower bounds for simple closed curves on nonpositively curved surfaces},    %
    pdfauthor={He},     %
    pdfkeywords={simple closed curves, nonpositive curvature, square-tiled surfaces} %
}

\newcommand{\calA}{\mathcal{A}}

\newcommand{\calC}{\mathcal{C}}
\newcommand{\calD}{\mathcal{D}}

\newcommand{\calF}{\mathcal{F}}

\newcommand{\calH}{\mathcal{H}}

\newcommand{\calL}{\mathcal{L}}

\newcommand{\calN}{\mathcal{N}}

\newcommand{\calP}{\mathcal{P}}
\newcommand{\calQ}{\mathcal{Q}}

\newcommand{\calS}{\mathcal{S}}

\newcommand{\calV}{\mathcal{V}}

\newcommand{\calY}{\mathcal{Y}}

\newcommand{\CC}{\mathbb{C}}

\newcommand{\RR}{\mathbb{R}}

\newcommand{\ZZ}{\mathbb{Z}}

\newtheorem{theorem}{Theorem}[section]
\newtheorem{proposition}[theorem]{Proposition}
\newtheorem{corollary}[theorem]{Corollary}
\newtheorem{lemma}[theorem]{Lemma}

\newtheorem{introthm}{Theorem}

\theoremstyle{definition}
\newtheorem{definition}[theorem]{Definition}

\newtheorem*{claim*}{Claim}

\newtheorem*{question*}{Question}
\newtheorem*{answer*}{Answer}
\newtheorem*{application*}{Application}

\theoremstyle{remark}
\newtheorem{remark}[theorem]{Remark}
\newtheorem*{remark*}{Remark}

\DeclareMathOperator{\I}{i}
\DeclareMathOperator{\Vol}{Vol}
\DeclareMathOperator{\Area}{Area}

\newcommand{\Aut}{\ensuremath{\operatorname{Aut}}\xspace}

\newcommand{\SL}{\ensuremath{\operatorname{SL}}\xspace}

\DeclarePairedDelimiter\abs{\lvert}{\rvert}
\DeclarePairedDelimiter\norm{\lVert}{\rVert}
\DeclarePairedDelimiter\cardinality{\lvert}{\rvert}

\DeclarePairedDelimiter{\parenthesis}{(}{)}
\newcommand{\of}[1]{\parenthesis{#1}}

\newcommand{\set}[1]{\left\{ #1 \right\}}

\newcommand{\st}{\colon}

\newcommand{\param}{{\mathchoice{\mkern1mu\mbox{\raise2.2pt\hbox{$
\centerdot$}}
\mkern1mu}{\mkern1mu\mbox{\raise2.2pt\hbox{$\centerdot$}}\mkern1mu}{
\mkern1.5mu\centerdot\mkern1.5mu}{\mkern1.5mu\centerdot\mkern1.5mu}}}

\newcommand{\Carc}{C_{\mathrm{arc}}}
\newcommand{\Ccuff}{C_{\mathrm{cuff}}}
\newcommand{\Cone}{C_1}
\newcommand{\Ctwo}{C_2}
\newcommand{\Cthree}{C_3}
\newcommand{\Cfour}{C_4}

\newcommand{\blue}[1]{{\color{blue}#1}}
\newcommand{\orange}[1]{\textcolor{orange}{#1}}

\newcommand{\Part}[0]{\mathrm{Part}}
\newcommand{\Full}[0]{\mathrm{Full}}

\newcommand{\sys}{\operatorname{sys}}

\newcommand{\bA}{\mathbf{A}}

\begin{document}
\begin{abstract}
Let $S$ be a surface of genus $g$ with $b$ boundary components and $c$ cusps, equipped with a complete metric of area one and nonpositive curvature, with geodesic boundary and cusp ends; when $S$ is closed, any locally CAT(0) metric of area one is allowed.
We show that the number of simple closed curves of length at most $L$ on $S$ is at least $C L^{6g-6+2b+2c}$ for every $L$ beyond a threshold determined by the topology, the boundary lengths, and the systole, and $C>0$ is independent of the metric. Unlike asymptotic results such as Mirzakhani's, this gives a bound on each individual surface at a prescribed length. Our proof follows Rivin's strategy of constructing a family of multicurves and extracting a positive proportion of simple curves. We identify a gap in his positive proportion argument and repair it using tools from square-tiled surfaces. The key input to our fix is an independence theorem for square-tiled surfaces, generalizing a result of Delecroix--Goujard--Zograf--Zorich.

\end{abstract}

\maketitle

\section{Introduction}\label{sec:introduction}
Let $S=S_{g,b,c}$ be an oriented surface of genus $g$ with $b$ boundary components and $c$ cusps. We assume that $3g-3+b+c>0$. For a metric $l$ on $S$, let $\calN(S,l,L)$ denote the number of isotopy classes of essential, nonperipheral simple closed curves whose $l$-geodesic representatives have length at most $L$. We are interested in a lower bound on $\calN (S,l,L)$.

For a fixed finite-area hyperbolic metric $X$, Rivin stated that $\calN(S,X,L)\asymp_X L^{6g-6+2b+2c}$ \cite{Riv01}. However, his lower-bound argument contains a gap, which we explain after Theorem~\ref{thm:main}.

Mirzakhani established the more precise asymptotic formula
\[
	\calN(S,X,L)\sim c(X)L^{6g-6+2b+2c},
\]
where $c(X)>0$ \cite{Mir08b}. Up to a topological normalization, the coefficient $c(X)$ is a continuous proper function on hyperbolic moduli space. Thus a positive lower bound for $c(X)$ over moduli space is already implicit in her work. Eskin--Mirzakhani--Mohammadi later proved a power-saving error term for each fixed hyperbolic metric \cite{EMM19}.

Geodesic currents provide a broader approach to these counting problems. Erlandsson--Souto developed this approach for curves of a fixed topological type \cite{ES16}. Erlandsson--Parlier--Souto subsequently proved that, for each fixed complete Riemannian metric, the number of curves of a given topological type and length at most $L$ has a positive asymptotic leading coefficient \cite[Corollary~1.3]{EPS16}.

Our main result is a lower bound of the correct order that holds at every sufficiently large length, with a threshold controlled by the systole alone. Here the \emph{systole} $\sys(S,l)$ is the length of a shortest essential nonperipheral closed curve on $(S,l)$.

\begin{introthm}\label{thm:main}
	Fix a topological type $(g,b,c)$ with $3g-3+b+c>0$ and boundary lengths $B=(B_1,\ldots,B_b)$. There exists a constant $C>0$ and a finite nonincreasing function $f$, depending only on $(g,b,c,B)$, with the following property. For every complete smooth Riemannian metric $l$ of area one and nonpositive curvature on $S$, with geodesic boundary of lengths $B$ and cusp ends,
	\[
		\calN(S,l,L)\geq C L^{6g-6+2b+2c}
		\qquad\text{for every }L\geq f(\sys(S,l)).
	\]
	When $S$ is closed, the same bound holds for every locally CAT(0) length metric $l$ of area one.
\end{introthm}

The point of Theorem~\ref{thm:main} is that it controls the count on a specific surface at a specific length. Mirzakhani's formula and the results above are asymptotic: they determine the growth of $\calN(S,l,L)$ as $L\to\infty$, but they do not say how large $L$ must be before the count is comparable to its asymptotic order. Even the power-saving error term of \cite{EMM19} carries constants that depend on the metric. Thus these results give no control, uniform in the metric, on the length at which the count reaches its asymptotic order. Theorem~\ref{thm:main} provides such control: once $L$ exceeds a threshold determined by the topology, the boundary lengths, and a lower bound for the systole, the count is at least a fixed multiple of $L^{6g-6+2b+2c}$, and the multiple does not depend on the metric. In particular, a lower bound $\sys(S,l)\geq\sigma$ places $(S,l)$ in a family of metrics with the common threshold $f(\sigma)$. 

Rivin's argument in \cite{Riv01} aims at a bound of this kind for hyperbolic metrics, and Aougab--Lahn--Loving--Miller made its dependence on the geometry explicit through the injectivity radius \cite[Appendix~A]{ALLM26}; the gap described below persists there. The strategy is to construct a family of multicurves of length at most $L$ by gluing arcs in the pairs of pants of a pants decomposition, and to show that a positive proportion of them are simple. Our proof follows this strategy. In Rivin's argument, however, the proportion step has a gap: in the argument leading to \cite[Theorem~4.1]{Riv01}, whether a gluing produces a single curve depends on the endpoint pairings on both sides of each cut curve, and the inductive count does not track how often these pairings join all the arcs into one cycle. Theorem~\ref{thm:intro-gluing} below supplies this missing step.

To count these gluings, consider filling pairs $(\alpha,\beta)$, where $\alpha$ is an unweighted pants decomposition and $\beta$ is a multicurve. Cutting $\beta$ along $\alpha$ gives a pattern of disjoint arcs with multiplicities. We count the ordered pairs up to orientation-preserving homeomorphism, so gluings that differ by full Dehn twists about the pants curves are identified.

\begin{introthm}\label{thm:intro-gluing}
	Fix the topological type of $\alpha$, a realizable arc pattern in a quadratic differential stratum $\calQ(\nu)$, and a nonempty open Jordan measurable set $U$ of admissible arc multiplicities normalized to sum to one. Among pairs in this stratum with the prescribed pattern, normalized multiplicities in $U$, and intersection number $\I(\alpha,\beta)\leq 2N$, the proportion for which $\beta$ is a single simple closed curve converges as $N\to\infty$ to a positive constant depending only on $\calQ(\nu)$.
\end{introthm}

Theorem~\ref{thm:intro-gluing} is proved as Corollary~\ref{thm:meander-count} below. The freedom to choose $U$ lets us apply the same proportion estimate to the regions of arc multiplicities allowed by a metric's length bound. If $\sys(S,l)\geq\sigma$, the lengths of a short marking (Section~\ref{sec:thick-thin}) are bounded in terms of $\sigma$, so the coefficients defining these regions range over a compact box. Monotonicity then reduces the count to finitely many coefficient vectors. Their thresholds give a common threshold $f(\sigma)$ once the full twists are restored.

To prove Theorem~\ref{thm:intro-gluing}, we consider the square-tiled surface associated to the pair $(\alpha,\beta)$ via the correspondence introduced in \cite{Delecroix2023Higher} and reviewed in Section~\ref{sec:square-tiled}. The arc pattern and its normalized multiplicities determine the horizontal data, while $\beta$ has one component precisely when the surface has one vertical band. The following theorem gives the asymptotic independence of the horizontal and vertical data.

\begin{introthm}\label{thm:intro-independence}
Let $\calL$ be a connected component of a stratum of Abelian or quadratic differentials, and let $\delta$ denote density among the square-tiled surfaces in $\calL$. Fix horizontal data $(\Gamma,h,U)$ and vertical data $(\Gamma',h',W)$, where $\Gamma$ and $\Gamma'$ are realizable separatrix diagrams, $h$ and $h'$ are admissible integer vectors of cylinder heights, and $U$ and $W$ are open Jordan measurable windows for normalized saddle-connection lengths.

Let $\calH_U$ be the set of square-tiled surfaces in $\calL$ with the prescribed horizontal data, and let $\calV_W$ be the corresponding set for the vertical data. Then $\calH_U$, $\calV_W$, and $\calH_U \cap \calV_W$ all have uniform densities, and
\[
 \delta(\calH_U\cap\calV_W)=\delta(\calH_U)\,\delta(\calV_W).
\]
\end{introthm}

For the gluing problem we only need a special case of Theorem~\ref{thm:intro-independence}, see Corollary~\ref{cor:im-independence}, which allows any Im-invariant vertical density set. Taking the surfaces with one vertical band gives the proportion in Theorem~\ref{thm:intro-gluing}.

Theorem~\ref{thm:intro-independence} is stronger than what we need and has other consequences outside of this problem. One consequence is that the joint distribution of the horizontal and vertical cylinder areas converges to the product of the one-directional laws (See Corollary~\ref{cor:product-law} and Remark~4.16). The one-direction distribution in genus $g$ is studied by Delecroix and Liu \cite[Theorem~1.4]{DL25}.

\noindent\textbf{Structure of the paper.}
Section~\ref{sec:thick-thin} establishes geometric bounds for nonpositively curved surfaces. Section~\ref{sec:arc-systems} introduces balanced arc-system coordinates and uses length estimates to count a family of multicurves. Section~\ref{sec:square-tiled} proves the independence theorem (Theorem~\ref{thm:intro-independence}) and applies the correspondence with square-tiled surfaces to obtain a positive proportion of simple curves for gluings counted up to full Dehn twists (Theorem~\ref{thm:intro-gluing}). Finally, Section~\ref{sec:gluing} restores the full-twist parameters, establishes the uniform lower bound on the fixed surface, and controls the length threshold in terms of the systole, completing the proof of Theorem~\ref{thm:main}.

\subsection*{Acknowledgements}{The author thanks Anton Zorich and Kasra Rafi for many helpful conversations. The author thanks Vincent Delecroix for suggesting the more general statement of Theorem~\ref{thm:intro-independence}. The author was partially supported by NSERC CGS-D.}

\subsection*{Declaration of AI use}
The idea for this paper was developed in November 2024 without using AI. The main structure of the manuscript was written without using AI. OpenAI's Codex was used to complete the writing. The author takes full responsibility for the final text and the mathematical content of the paper.

\section{Thick--thin decomposition for surfaces of nonpositive curvature}\label{sec:thick-thin}
We first reduce the closed case of Theorem~\ref{thm:main} to the smooth case.

\begin{lemma}\label{lem:closed-metric-comparison}
Let $d$ be a locally CAT(0) length metric of area one on a closed surface $S$. There is a smooth Riemannian metric $h$ of nonpositive curvature and area one on $S$ such that $d(\gamma)\leq 2h(\gamma)$ for every essential closed curve class $\gamma$, where each side denotes the minimum length in the free homotopy class.
\end{lemma}
\begin{proof}
By \cite[Theorem~1.4]{CHRT23}, there are smooth metrics of nonpositive curvature whose distances converge uniformly to $d$ and whose areas have limit superior one. Pass to a subsequence whose areas tend to one and rescale to area one. Uniform convergence persists because $(S,d)$ has finite diameter.

By compactness, choose $r>0$ so that each $d$-ball of radius $3r$ lies in a topological disk. Choose a normalized approximant $h$ whose distance function differs from $d$ by less than $r/2$ everywhere. An essential $h$-geodesic has length $T\geq r$, since a shorter loop lies in one such disk. Divide it into $\lceil T/r\rceil$ arcs of equal length, each between $r/2$ and $r$. Replace each arc by a shortest $d$-path with the same endpoints. Both paths lie in the $d$-ball of radius $2r$ about their initial point, so they are homotopic relative to their endpoints. The replacement has length at most the original arc length plus $r/2$, hence at most twice the original length. Concatenating gives the claimed inequality.
\end{proof}

Lemma~\ref{lem:closed-metric-comparison} gives $\calN(S,d,L)\geq\calN(S,h,L/2)$ and $\sys(S,h)\geq\sys(S,d)/2$. Thus, if $C$ and $f$ give the bound in Theorem~\ref{thm:main} for smooth closed metrics, then $2^{-(6g-6)}C$ and $s\mapsto 2f(s/2)$ give the corresponding bound for all closed locally CAT(0) metrics of area one.

In this section, let $S=S_{g,b,c}$ be equipped with a complete smooth Riemannian metric $l$ of area one and nonpositive curvature, with geodesic boundary and cusp ends. Writing $K$ for the Gaussian curvature, we use the finite-area Gauss--Bonnet identity
\begin{equation}\label{eqn:finite-area-gauss-bonnet}
	\int_SK\,dA=2\pi\chi(S).
\end{equation}
For compact $S$ this is the usual Gauss--Bonnet theorem; in the cusped case it is the finite-area version obtained by exhausting the cusp ends.

We call an embedded annulus \emph{regular} if it is foliated by smooth curves at constant distance from one of its boundary components. The following lemma concerns a regular annulus whose inner boundary is a short geodesic.

\begin{lemma}\label{lem:expanding-cylinder}
	Let $\ell_0>0$, and let $\alpha$ be a simple closed geodesic in $S$ such that $l(\alpha)<\ell_0$. Let $A_t(\alpha)$ be a regular annulus bounded by $\alpha$ and a simple closed curve $\alpha_t$ at distance $t$ from $\alpha$. Then
		\[
			l(\alpha_t)
			\leq \ell_0+\frac{-2\pi\chi(S)}{\ell_0}
			=: \Cone(g,b,c,\ell_0).
		\]
\end{lemma}
\begin{proof}
	For $0\leq s\leq t$, let $A_s$ be the subannulus bounded by $\alpha$ and $\alpha_s$, and set $\lambda(s)=l(\alpha_s)$. First variation of length and Gauss--Bonnet on $A_s$ give
	\begin{equation}\label{eqn:parallel-length-derivative}
		\lambda'(s)=\int_{\alpha_s}k_g\,d\ell
		=-\int_{A_s}K\,dA.
	\end{equation}
	Here the geodesic-curvature sign is chosen with respect to the normal pointing away from $\alpha$. Since $K\leq0$, equations \eqref{eqn:finite-area-gauss-bonnet} and \eqref{eqn:parallel-length-derivative} imply
	\begin{equation}\label{eqn:parallel-length-derivative-bound}
		0\leq \lambda'(s)\leq\int_S-K\,dA=-2\pi\chi(S).
	\end{equation}
	In particular, $L$ is nondecreasing.

	If $\lambda(t)\leq\ell_0$, there is nothing to prove. Otherwise, continuity and $\lambda(0)<\ell_0$ give $t_0\in(0,t)$ with $\lambda(t_0)=\ell_0$. Monotonicity gives $\lambda(s)\geq\ell_0$ for $s\in[t_0,t]$. By the coarea formula and the area-one hypothesis,
	\[
		1\geq\Area(A_t\setminus A_{t_0})
		=\int_{t_0}^t\lambda(s)\,ds
		\geq\ell_0(t-t_0).
	\]
	Thus $t-t_0\leq1/\ell_0$. Integrating \eqref{eqn:parallel-length-derivative-bound} from $t_0$ to $t$ now yields
	\[
		\lambda(t)\leq \lambda(t_0)+\bigl(-2\pi\chi(S)\bigr)(t-t_0)
		\leq\ell_0+\frac{-2\pi\chi(S)}{\ell_0}.
	\]
\end{proof}

We would like to work with a \emph{short pants decomposition}, that is, a pants decomposition whose curve lengths are bounded in terms of the topology, the area, and the lengths of the boundary components.

For a closed surface, we first cut along a shortest geodesic. The following lemma provides the required bound on its length.

\begin{lemma}\label{lem:shortest-curve}
	Let $S=S_g$ be a closed surface of genus $g\geq2$, equipped with a complete smooth Riemannian metric $l$ of area one and nonpositive curvature. Then the shortest essential curve on $S$ has length at most $2/\sqrt{\pi}$.
\end{lemma}
\begin{proof}
	Let $\sigma=\sys(S,l)$, and fix $p\in S$. For $0<r<\sigma/2$, the covering projection $q\colon\widetilde S\to S$ is injective on the ball $B(\widetilde p,r)$ about any lift $\widetilde p$ of $p$. Indeed, a failure of injectivity would produce a nontrivial deck transformation whose displacement of $\widetilde p$ is less than $2r$. Projecting a path realizing this displacement would give an essential loop of length less than $2r<\sigma$, a contradiction.

	By Cartan--Hadamard, the exponential map at $\widetilde p$ gives global polar coordinates on $\widetilde S$. Write the area element in these coordinates as $J(s,\theta)\,ds\,d\theta$. The radial Jacobi equation gives
	\[
		\frac{\partial^2J}{\partial s^2}
		=-K(s,\theta)J(s,\theta)\geq0,
		\qquad J(0,\theta)=0,
		\qquad \frac{\partial J}{\partial s}(0,\theta)=1.
	\]
	Consequently, $J(s,\theta)\geq s$, and hence
	\[
		\Area(B(\widetilde p,r))
		=\int_0^{2\pi}\int_0^rJ(s,\theta)\,ds\,d\theta
		\geq\pi r^2.
	\]
	The ball projects isometrically into $S$, so $1=\Area(S)\geq\pi r^2$. Letting $r\nearrow\sigma/2$ gives
	\[
		\sys(S,l)=\sigma\leq\frac{2}{\sqrt\pi}.
	\]
\end{proof}
We now record the resulting bound in the form needed below.
\begin{lemma}\label{lem:short-pants}
	Let $S=S_{g,b,c}$ be a surface of genus $g$ with $b$ geodesic boundary components and $c$ cusps, equipped with a complete smooth Riemannian metric $l$ of area one and nonpositive curvature. Let $B = (B_1, B_2, \ldots, B_b)$ be the lengths of the boundary components. Then there is a pants decomposition $\calP$ of $S$ such that for each $\alpha \in \calP$,
	\[
	l(\alpha) \leq \Ccuff,
	\]
	for some $\Ccuff = \Ccuff(g,b,c,B)$.
\end{lemma}
\begin{proof}
	If $b+c=0$, choose a systolic geodesic $\gamma_0$. By Lemma~\ref{lem:shortest-curve}, $l(\gamma_0)\leq2/\sqrt\pi$. Cut $S$ along $\gamma_0$ and apply the construction below to each resulting component, treating the copies of $\gamma_0$ as geodesic boundary components. The areas of these components are at most one and their new boundary lengths are bounded by $2/\sqrt\pi$. Adding $\gamma_0$ to the resulting decompositions gives the required conclusion. We may therefore assume that $b+c>0$.

	Attach to the $i$th geodesic boundary component a round hemisphere whose equator has length $B_i$, and mark its pole. The area of this hemisphere is $B_i^2/(2\pi)$. After smoothing along the seams with area cost at most one, this produces a surface with the same genus and with $b$ marked points; its area is at most
	\[
		2+\sum_{i=1}^b\frac{B_i^2}{2\pi}.
	\]
	The cusp ends may likewise be replaced by caps of arbitrarily small area, with one marked point on each cap. This is the compactification procedure used in the proof of \cite[Remark~6.12]{BPS12}.

	By \cite[Theorem~6.10]{BPS12}, the resulting closed Riemannian surface with $b+c$ marked points has a pants decomposition relative to the marked points whose total length is at most
	\[
		C(g,b+c)
		\left(2+\sum_{i=1}^b\frac{B_i^2}{2\pi}\right)^{1/2}.
	\]
	Here we have rescaled the area-normalized statement of that theorem. As in the proof of \cite[Corollary~6.11]{BPS12}, the decomposition curves can be pushed off the caps without increasing their lengths. They therefore lie in $S$ and form a pants decomposition relative to its geodesic boundary components and cusps. In particular, every curve has length at most
	\[
		\Ccuff(g,b,c,B)
		=C(g,b+c)
		\left(2+\sum_{i=1}^b\frac{B_i^2}{2\pi}\right)^{1/2}.
	\]
\end{proof}

Now given a short pants decomposition $\calP$ of $S$, take its curves to be geodesic representatives, which does not increase their lengths. We may extend it to a geometric decomposition $(\calA, \calY)$ as follows. For each $\alpha \in\calP$, choose $A_\alpha$ to be a maximal regular annulus in $S$ whose core is $\alpha$ so that the chosen annuli are pairwise disjoint. Let
\[
\calA = \set{A_\alpha \st \alpha \in \calP},
\]
and let
\[
	\calY = \set{Y \st \text{$Y$ is a connected component of $S \setminus \bigcup_{A \in \calA} A$}}.
\]
By Lemma~\ref{lem:expanding-cylinder} with $\ell_0=\Ccuff$, each $A\in \calA$ satisfies
\[
	l (\partial A) \leq \Cone(g,b,c,\Ccuff).
\]
This gives the following lemma.
\begin{lemma}\label{lem:thick-thin}
	Let $\calP$ be a short pants decomposition of $S$. Then $S$ admits a geometric decomposition $(\calA, \calY)$ where
	\begin{itemize}
		\item $\calA$ consists of disjoint annuli $A_\alpha$, each of which is a maximal regular neighborhood of a curve $\alpha \in \calP$;
		\item $\calY$ consists of pairs of pants that are components of $S\setminus\bigcup_{A\in\calA}A$;
		\item there exists $\Ctwo=\Ctwo(g,b,c,B)$ such that for each subsurface $Y \in \calY$,
			\[
				l(\partial Y) \leq  \Ctwo.
			\]
	\end{itemize}
\end{lemma}

Recall that $\sys(S,l)$ denotes the systole; we abbreviate it as $\sys(l)$. The following estimate will also control the lengths of the transverse curves in a marking.
\begin{lemma}\label{lem:width-systole}
	For each curve $\alpha_i\in\calP$, let $\ell_i=l(\alpha_i)$ and let $w_i$ be the full transverse width of its regular annulus $A_{\alpha_i}$, measured by the distance parameter of its regular foliation. Then
	\[
		w_i \leq \frac{1}{\ell_i} \leq \frac{1}{\sys (l)}.
	\]
\end{lemma}
\begin{proof}
	Parametrize the regular foliation of $A_{\alpha_i}$ by transverse distance $t\in(0,w_i)$, and denote its leaves by $\beta_t$. Each $\beta_t$ is freely homotopic to $\alpha_i$. A closed geodesic on a nonpositively curved surface minimizes length in its free homotopy class; hence $l(\beta_t)\geq\ell_i$. Therefore
	\[
		1
		\geq \Area(A_{\alpha_i})
		=\int_0^{w_i}l(\beta_t)\,dt
		\geq w_i\ell_i.
	\]
	If a boundary leaf is a limiting leaf of a maximal annulus, apply this calculation first to compact regular subannuli and exhaust $A_{\alpha_i}$.
\end{proof}

Fix a short pants decomposition $\calP=\{\alpha_1,\ldots,\alpha_s\}$ as in Lemma~\ref{lem:short-pants}, where $s=3g-3+b+c$. For each $\alpha_i\in\calP$, a \emph{transversal} is an essential nonperipheral simple closed curve disjoint from every other curve of $\calP$ and meeting $\alpha_i$ minimally. Choose a transversal $\delta_i$ of shortest $l$-length among all such transversals, allowing all twist classes, and take a geodesic representative. We call
\[
 \mu_l=\calP\cup\set{\delta_i:1\leq i\leq s}
\]
a \emph{short marking} for $l$, and define its \emph{size} by
\[
 M(l)=\max_{\gamma\in\mu_l}l(\gamma).
\]
The choices of the short pants decomposition and shortest transversals need not be unique. The following lemma bounds the size of every short marking obtained this way.
\begin{lemma}\label{lem:marking-systole}
 Let $\sys(l)$ denote the length of a shortest essential nonperipheral closed curve on $(S,l)$. There is a constant $\Cthree$, depending only on the topological type and the prescribed boundary lengths, such that
 \[
  \sys(l)\leq M(l)\leq \frac{2}{\sys(l)}+\Cthree.
 \]
\end{lemma}
\begin{proof}
 Every marking curve is essential and nonperipheral, so $M(l)\geq\sys(l)$.

 For the upper bound, we use the bounded arcs of Lemma~\ref{lem:arcs-bounded} (proved in Section~\ref{sec:arc-systems}, independently of the present lemma) to construct comparison transversals. Label the boundary components of $A_{\alpha_i}$ by $\alpha_i^+$ and $\alpha_i^-$. According as the two sides of $\alpha_i$ belong to the same or distinct pairs of pants, choose a seam joining these boundary components or an essential returning arc based at each of them. The required arcs can be assembled from a bounded number of the arcs in Lemma~\ref{lem:arcs-bounded} and boundary subarcs. In particular, a returning arc can be obtained by following a seam to another boundary, going around that boundary, and returning along a parallel copy of the seam. Taking the boundary of a small regular neighborhood gives an embedded representative. Lemmas~\ref{lem:arcs-bounded} and \ref{lem:thick-thin} therefore bound the total length of the chosen arcs by a constant depending only on the fixed data.

 Close the seam across $A_{\alpha_i}$ in the first case, and join the two returning arcs by two disjoint crossings of $A_{\alpha_i}$ in the second. Choose the endpoint pairing and twist to obtain a simple transversal $\eta_i$. Each crossing costs $w_i$; matching the endpoints requires only a bounded number of boundary subarcs, whose lengths are bounded by Lemma~\ref{lem:expanding-cylinder}. Thus, after taking a geodesic representative,
 \[
  l(\eta_i)\leq \Cfour+2w_i,
 \]
 where $\Cfour$ depends only on the topological type and prescribed boundary lengths. Since $\delta_i$ is a shortest transversal, Lemma~\ref{lem:width-systole} gives the individual estimate
 \[
  l(\delta_i)\leq l(\eta_i)\leq \Cfour+\frac{2}{\ell_i}
  \leq \Cfour+\frac{2}{\sys(l)}.
 \]
 Finally, the pants curves have length at most $\Ccuff$ by Lemma~\ref{lem:short-pants}. Taking the maximum over all marking curves and choosing $\Cthree\geq\max\{\Ccuff,\Cfour\}$ proves the upper bound.
\end{proof}

\section{Arc-system coordinates and length bounds}\label{sec:arc-systems}
In this section, we parametrize a family of multicurves on $S=S_{g,b,c}$ by balanced arc systems and fractional twists. The square-tiled-surface count of the next section will show that a positive proportion of the resulting quotient data give simple multicurves.

Our construction is based on the \emph{projection} of the multicurve on a subsurface.
\begin{definition}\label{def:projection}
	Let $\gamma$ be a multicurve in $S$ and let $Y$ be a subsurface of $S$. The \emph{projection} of $\gamma$ on $Y$, denoted by $\gamma |_Y$, is the collection of arcs and curves on $Y$ obtained by identifying homotopic copies of $\gamma \cap Y$.
\end{definition}

\begin{figure}[h]
	\centering
	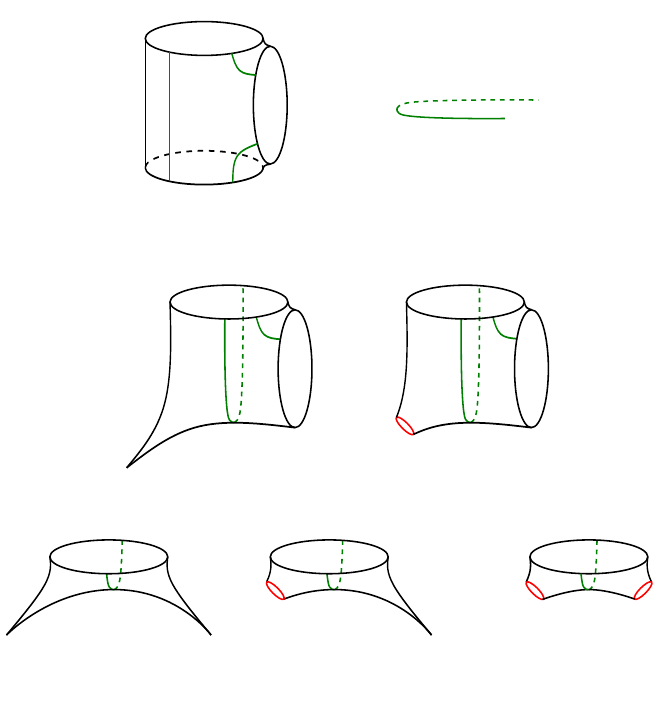
	\caption{Arc patterns on the complementary pairs of pants of $S$. Curves colored red are boundary components of $S$. Here $k_i$ denotes the number of endpoints of the represented multi-arc on $\alpha_i$. Type 1.1 applies when the $k_i$ satisfy the triangle inequalities. Type 1.2 is shown, after relabelling, for $k_2>k_1+k_3$. In Types 2.1 and 2.2, relabel the two pants curves so that $k_1\geq k_2$. The other endpoint orderings are obtained by permuting the cuff labels.}\label{fig:thickparts}
\end{figure}

Let $\calP$ be a short pants decomposition as in Lemma~\ref{lem:short-pants}, and let $(\calA, \calY)$ be the induced geometric decomposition. Figure~\ref{fig:thickparts} classifies the complementary pairs of pants by their cusps and boundary components shared with $S$. We count multicurves transverse to $\calP$ whose projection to each $Y\in\calY$ is one of the disjoint arc patterns shown, up to permutation of the cuffs. The endpoint counts determine the pattern on each pair of pants. We first bound the lengths of the arcs.

\begin{lemma}\label{lem:arcs-bounded}
	There exists $\Carc = \Carc(g,b,c,B)\geq1$ such that all the arcs in Figure~\ref{fig:thickparts} have length bounded above by $\Carc$.
\end{lemma}
\begin{proof}
	Let $\Ctwo$ be the bound on the length of boundary components of each $Y \in \calY$ as in Lemma~\ref{lem:thick-thin}. If $Y$ is of Type 1.1 or 1.2, all three boundary components of $Y$ are boundary components of some maximal annuli. Hence two pairs among the three boundary components must intersect by maximality. Labelling the arcs as in Figure~\ref{fig:thickparts}, we see that $\gamma_{12}$ and $\gamma_{23}$ can be chosen arbitrarily short. In Type 1.1,
	\[
		l(\gamma_{13}) \leq l(\alpha_1)+l(\alpha_2)+l(\alpha_3) \leq 3\Ctwo.
	\]
	In Type 1.2,
	\[
		l(\gamma_{22}) \leq l(\alpha_2) + l (\alpha_1) \leq 2 \Ctwo.
	\]

	If $Y$ is of Type 2.1 or Type 2.2, $\alpha_1$ and $\alpha_2$ must intersect by maximality of regular annuli. Hence $\gamma_{12}$ can be chosen arbitrarily short, and
	\[
		l(\gamma_{11}) \leq l(\alpha_1) + l(\alpha_2) \leq 2 \Ctwo.
	\]

	If $Y$ is of Type 3.1, 3.2, or 3.3, maximality of the annulus with $\gamma$ as a boundary component implies that $\gamma$ can be chosen arbitrarily short.
	\end{proof}

A constructive way of thinking about this family of multicurves is as follows. We take a collection of arcs on $S - \calP$ made up of parallel copies of arcs in Figure~\ref{fig:thickparts}, and then identify their endpoints along the curves in $\calP$ via fractional twists. For this construction to work, there are some restrictions on the number of arcs in each subsurface. This is captured by the following definition.

\begin{definition}\label{def:balanced-arc-system}
	Let $\calP$ be a multicurve on $S$. A \emph{balanced arc system on $S-\calP$} is a collection of smooth pairwise nonintersecting arcs on $S - \calP$ such that
	\begin{itemize}
		\item the endpoints of all arcs are on boundary components that came from cutting $S$ along $\calP$,
		\item each arc approaches the boundary transversely, and
		\item the two boundary copies of each component of $\calP$ have the same number of arc endpoints.
	\end{itemize}
	We say a balanced arc system is \emph{of type $\bA$} if $\bA$ is the collection of arcs obtained by identifying all homotopic arcs in the balanced arc system.
\end{definition}

Let $\mathfrak A$ denote the finite collection of global reduced arc types obtained by choosing an allowed pattern on each $Y\in\calY$, including patterns obtained by omitting arcs of zero multiplicity. Thus a member $\bA=\bigcup_Y \bA_Y$ is a single disjoint arc type; $\mathfrak A$ records alternative types, rather than a simultaneous union of intersecting arcs.

\begin{lemma}\label{lem:admissible-weights}
An endpoint vector $(k_\alpha)_{\alpha\in\calP}\in\ZZ_{>0}^{\calP}$ is realized by a unique balanced arc system using the allowed patterns, up to isotopy with endpoints free to move on the cuffs, if and only if:
\begin{itemize}
\item on a pair of pants with three pants cuffs, $k_1+k_2+k_3$ is even;
\item on a pair of pants of Type 2.1 or 2.2, $k_1$ and $k_2$ have the same parity;
\item on a pair of pants of Type 3.1, 3.2, or 3.3, $k_\alpha$ is even.
\end{itemize}
Here $k_i=k_{\alpha_i}$ locally. In particular, every positive even endpoint vector is realizable. For a fixed reduced type $\bA$, let $K_\bA\subset\RR_{>0}^{\calP}$ be the cone where its arc multiplicities are strictly positive. These cones partition the positive orthant, with lower-dimensional types accounting for the walls.
\end{lemma}
\begin{proof}
For three pants cuffs, if the triangle inequalities hold, use Type 1.1 with
\[
 m_{12}=\frac{k_1+k_2-k_3}{2},\qquad
 m_{13}=\frac{k_1+k_3-k_2}{2},\qquad
 m_{23}=\frac{k_2+k_3-k_1}{2}.
\]
If a triangle inequality fails, relabel so that $k_2>k_1+k_3$. Use Type 1.2 with
\[
 m_{12}=k_1,\qquad m_{22}=\frac{k_2-k_1-k_3}{2},\qquad m_{23}=k_3.
\]
For Types 2.1 and 2.2, relabel so that $k_1\geq k_2$ and use
\[
 m_{12}=k_2,\qquad m_{11}=\frac{k_1-k_2}{2}.
\]
For Types 3.1--3.3, use $k_\alpha/2$ copies of the returning arc. These multiplicities are nonnegative integers exactly under the stated parity conditions. Omit any arc with zero multiplicity; on a wall the adjacent descriptions then give the same reduced arc system. The endpoint counts determine which case applies and every multiplicity within it, proving uniqueness. Counting endpoints also proves necessity of the parity conditions. The same formulas over the reals give the cones $K_\bA$.
\end{proof}

For $\bA\in\mathfrak A$, let $MC_\bA(L,N)$ be the set of isotopy classes of multicurves of length at most $L$, with at most $N$ complementary arc components, whose reduced complementary arc type is $A$. Define
\[
 MC(L,N)=\bigcup_{\bA\in\mathfrak A}MC_\bA(L,N).
\]
This union is disjoint, since the reduced type is determined by the multicurve. The following lemma gives an upper bound on the length of multicurves constructed this way.

\begin{lemma}\label{lem:arc-system-length}
	Let \(\bA\in\mathfrak A\), and let \((k_\alpha)_{\alpha\in\calP}\) be an admissible integer endpoint vector in the chamber \(K_\bA\). For each \(\alpha\in\calP\), let \(w_\alpha\) be the width of \(A_\alpha\), and glue the balanced arc system across \(\alpha\) with nonnegative integer fractional-twist parameter \(t_\alpha\). The resulting multicurve \(\gamma\) satisfies
	\[
		l(\gamma)
		\leq
		\underbrace{\Carc\sum_{\alpha\in\calP}k_\alpha}_{\text{pants arcs}}
		+\underbrace{\sum_{\alpha\in\calP}k_\alpha w_\alpha}_{\text{annulus crossings}}
		+\underbrace{\sum_{\alpha\in\calP}t_\alpha l(\alpha)}_{\text{twisting}}.
	\]
\end{lemma}
\begin{proof}
	After cutting along \(\calP\), each boundary copy of \(\alpha\) contains \(k_\alpha\) endpoints. Since every arc has two endpoints, the total number of arcs in the complementary pairs of pants is \(\sum_{\alpha\in\calP}k_\alpha\). By Lemma~\ref{lem:arcs-bounded}, these arcs have total length at most
	\[
		\Carc\sum_{\alpha\in\calP}k_\alpha.
	\]
	Inside \(A_\alpha\), the \(k_\alpha\) transverse strands contribute at most \(k_\alpha w_\alpha\), while the fractional twist contributes at most \(t_\alpha l(\alpha)\). Summing the estimates over the pairs of pants and the annuli gives the result.
\end{proof}
The following lemma gives a lower bound on the number of multicurves constructed this way.
\begin{lemma}\label{lem:count-arc-systems}
Set $s=\cardinality{\calP}=3g-3+b+c>0$, $\ell_i=l(\alpha_i)$, and $\widetilde w_i=\Carc+w_i$. Put
\[
 N_L=\left\lceil\frac{L}{2\min_i \widetilde w_i}\right\rceil.
\]
For every $L\geq8s\max_i \widetilde w_i$,
\[
 \cardinality{MC(L,N_L)}
 \geq \frac{L^{2s}}{(16s^2)^s\prod_{i=1}^s \widetilde w_i\ell_i}
 \geq \frac{L^{2s}}{(16s^2)^s(\Carc\Ccuff+1)^s}.
\]
In particular, the lower leading coefficient is independent of the metric; the sufficient length threshold may depend on the metric.
\end{lemma}
\begin{proof}
Retain the endpoint and integer fractional-twist coordinates satisfying
\[
 k_i\in2\ZZ_{>0},\qquad k_i\leq\frac{L}{2s \widetilde w_i},\qquad
 t_i\in\ZZ_{\geq0},\qquad t_i\leq\frac{L}{2s\ell_i}.
\]
Every retained endpoint vector is realizable by Lemma~\ref{lem:admissible-weights}; its allowed pattern may vary with $k$. Lemma~\ref{lem:arc-system-length} gives
\[
 l(\gamma)\leq\sum_i \widetilde w_i k_i+\sum_i\ell_i t_i\leq L.
\]
The total number of complementary arcs is $\sum_i k_i$, and
\[
 \sum_i k_i\leq\frac{L}{2s}\sum_i\frac1{\widetilde w_i}
 \leq\frac{L}{2\min_i \widetilde w_i}\leq N_L.
\]
Fix reference seams and an integer twist convention along each pants curve, with one full Dehn twist changing $t_i$ by $k_i$. The endpoint vector specifies the complementary arc system, and together with the twist coordinates gives Dehn--Thurston coordinates. Thus distinct retained coordinate vectors determine distinct isotopy classes.

Since $L/(4s \widetilde w_i)\geq2$, the number of positive even endpoint choices is
\[
 \prod_i\left\lfloor\frac{L}{4s \widetilde w_i}\right\rfloor
 \geq\frac{L^s}{(8s)^s\prod_i \widetilde w_i}.
\]
For each endpoint vector, the number of twist choices is at least
\[
 \prod_i\left(\left\lfloor\frac{L}{2s\ell_i}\right\rfloor+1\right)
 \geq\frac{L^s}{(2s)^s\prod_i\ell_i}.
\]
Multiplication proves the first inequality. For the second, use the short-pants bound and the annulus area bound:
\[
 \widetilde w_i\ell_i=\Carc\ell_i+w_i\ell_i\leq\Carc\Ccuff+1.
\]
\end{proof}

Lemma~\ref{lem:count-arc-systems} counts all allowed patterns together. To obtain a lower bound for simple curves, we must show that a positive proportion of this same family consists of simple curves, including after the full Dehn twists are restored. Section~\ref{sec:square-tiled} proves such a proportion for gluings counted up to full twists, and Section~\ref{sec:gluing} (Theorem~\ref{thm:combinatorial} and Corollary~\ref{cor:fixed-surface-simple-count}) transfers it to the family counted here.

\section{Square-tiled surfaces}\label{sec:square-tiled}
We use square-tiled surfaces to show that a positive proportion of gluings, counted modulo full Dehn twists, yield a single simple closed curve. We follow \cite{Delecroix2017enumeration} for the background.

\subsection{Jenkins--Strebel differentials}\label{subsec:jenkins-strebel}

A \emph{Jenkins--Strebel differential} is an Abelian or quadratic differential whose leaves of the horizontal foliation are either closed or connect critical points. The \emph{separatrix diagram} of a Jenkins--Strebel differential records the ribbon graph of horizontal saddle connections and the pairing of its boundary components into cylinders. See \cite{Kontsevich2003connected} and \cite{Delecroix2017enumeration} for more details.

Removing the union of all horizontal saddle connections of an Abelian Jenkins--Strebel differential from the associated translation surface decomposes the surface into a union of \emph{maximal cylinders}. Suppose that the separatrix diagram $\Gamma$ has $d$ horizontal saddle connections, ordered as $\gamma_1,\ldots,\gamma_d$, and let $m$ be the number of maximal cylinders. Any Jenkins--Strebel differential $X$ having separatrix diagram $\Gamma$ is completely determined by the following additional length data:
\begin{itemize}
	\item the horizontal saddle-connection length vector
	$\ell_\Gamma(X)=(\ell_1(X),\ldots,\ell_d(X))\in\RR_{>0}^d$, where $\ell_i(X)$ is the length of $\gamma_i$,
	\item the horizontal cylinder-height vector
	$h_\Gamma(X)=(h_1(X),\ldots,h_m(X))\in\RR_{>0}^m$, where $h_j(X)$ is the height of cylinder $j$,
	\item the horizontal cylinder-twist vector
	$t_\Gamma(X)=(t_1(X),\ldots,t_m(X))$, where $t_j(X)$ is the twist of cylinder $j$, taken modulo its width,
\end{itemize}
satisfying the constraint that the sums of the lengths of saddle connections on the top and bottom boundary components of each maximal horizontal cylinder are the same.

Let $A_\Gamma=(a_{ji})$ be the $m\times d$ matrix whose entry $a_{ji}$ is the number of occurrences of $\gamma_i$ on the top boundary of cylinder $j$ minus its number of occurrences on the bottom boundary. This convention also accounts for repeated saddle connections in the quadratic case.
Thus a positive length vector $\ell\in\RR_{>0}^d$ is admissible for $\Gamma$ exactly when
\[
	A_\Gamma \ell=0.
\]

For the rest of the section, let $\calL$ be a connected component of some stratum of Abelian or quadratic differentials, and denote by $\calL_\ZZ$ the set of square-tiled surfaces in $\calL$.

\subsection{Horocyclic invariance}
A stratum of Abelian differentials has local period coordinates in the direct sum
\[
	H^1(S,\Sigma ; \CC )= H^1(S,\Sigma;\RR) \oplus H^1(S,\Sigma;i\RR).
\]
This endows the stratum with a pair of transverse foliations: locally, leaves of the Im-foliation are preimages of points under projection to $H^1(S,\Sigma;\RR)$, and leaves of the Re-foliation are fibers of the projection to $H^1(S,\Sigma;i\RR)$.
\begin{definition}\label{def:re-im-invariant}
	A subset $\calD_\ZZ \subset \calL_\ZZ$ of square-tiled surfaces in $\calL$ is Re-invariant (respectively Im-invariant) if for any point $X$ in $\calD_\ZZ$ all points of $\calL_\ZZ$ located in the leaf of the Re-foliation (respectively Im-foliation) in $\calL$ passing through $X$ also belong to $\calD_\ZZ$.
\end{definition}

Consider the horocyclic subgroups of $\SL_2(\RR)$
\[
	U_h(\ZZ) = \set{ \begin{pmatrix}1 & t\\ 0 & 1 \end{pmatrix} \st t \in \ZZ  }
	\quad \text{and} \quad
	U_v(\ZZ) = \set{ \begin{pmatrix}1 & 0\\ t & 1 \end{pmatrix} \st t \in \ZZ  }
\]
which act along the leaves of the Re-foliation and Im-foliation respectively. Hence any Re-invariant (respectively Im-invariant) subset of square-tiled surfaces is automatically $U_h(\ZZ)$-invariant (respectively $U_v(\ZZ)$-invariant).

Let $\Gamma$ be a separatrix diagram realizable in $\calL$. Given an integer height vector $h$ and a subset $\widetilde U$ of (unnormalized) length vectors admissible for $\Gamma$, denote by $\calL^{horiz}_{\ZZ,\Gamma,h,\widetilde U}$ the set of square-tiled surfaces in $\calL_\ZZ$ having separatrix diagram $\Gamma$, vector $h$ of cylinder heights, and vector $\ell\in\widetilde U$ of saddle-connection lengths.

\begin{lemma}\label{lem: U-invariant}
	Let $\Gamma$ be a separatrix diagram, $h$ an admissible vector of heights, and $\widetilde U$ a set of admissible, unnormalized saddle-connection length vectors. The subset $\calL^{horiz}_{\ZZ,\Gamma,h,\widetilde U}$ is invariant under the action of $U_h(\ZZ)$.
\end{lemma}
\begin{proof}
	For any Jenkins--Strebel Abelian differential $(X,\omega)\in\calL^{horiz}_{\ZZ,\Gamma,h,\widetilde U}$, the action of $U_h(\ZZ)$ fixes the lengths of horizontal saddle connections and the heights of maximal horizontal cylinders and varies the twist parameters.
\end{proof}

\subsection{Density and uniform density}
Following the notation of \cite{Delecroix2017enumeration}, let $\calL \subset \calH(\kappa)$ be an invariant arithmetic orbifold in some stratum of Abelian differentials. Let $D_\ZZ$ be a subset of $\calL_\ZZ$. For any subset $V \subset \calL$, we use the following notation for the \emph{cones} over $V$
\[
	C_R V := \set{(X,r\cdot \omega )\st (X,\omega)\in V,\ 0<r\leq R}.
\]

Define the counting function
\[
	\calN_{D_\ZZ}(V,N) := \abs{\set{ X \in V \cap D_\ZZ \st \Area(X) \leq N }}
	= \abs{V \cap D_\ZZ \cap C_{\sqrt{N}}\calL_1},
\]
where $\calL_1$ is the unit hyperboloid of Abelian differentials of area $1$ in $\calL$.
\begin{definition}\label{def:density}
We say that $D_\ZZ$ is a \emph{density subset} of $\calL_\ZZ$ if the following limit exists
\[
	\delta(D_{\ZZ}) := \lim_{N \to \infty} \frac{\calN_{D_\ZZ}(\calL,N)}{\calN_{\calL_\ZZ}(\calL,N)}.
\]
The limit $\delta(D_{\ZZ})$ is called the \emph{density} of $D_\ZZ$.

\end{definition}

\begin{definition}\label{def:uniform-density}
	We say that $D_\ZZ$ has a \emph{uniform density} if for any open cone $C$ such that $\Vol_1 (\partial C \cap \calL_1) = 0$, we have
\[
	\lim_{N \to \infty} \frac{\calN_{D_\ZZ}(C,N)}{\calN_{\calL_\ZZ}(C,N)} = \delta(D_{\ZZ}).
\]
Here $\Vol$ is lattice-normalized Masur--Veech measure and, writing $D=\dim_\CC\calL$, the induced measure on the unit-area subset is $\Vol_1(B)=2D\,\Vol(C_1B)$ for measurable $B\subset\calL_1$.
\end{definition}

We use the following local criterion for uniform density.
\begin{proposition}[{\cite[Proposition 4.6]{Delecroix2017enumeration}}]
	A subset $D_\ZZ \subset \calL_\ZZ$ has uniform density if and only if for any relatively compact set $V \subset \calL$ with $\Vol(V)>0$ and $\Vol(\partial V)=0$, we have
	\[
		\lim_{\epsilon \to 0^+} \frac{\cardinality{\epsilon D_\ZZ \cap  V}}{\cardinality{\epsilon \calL_\ZZ \cap V }} = \delta(D_\ZZ).
	\]
\end{proposition}

The following theorem of \cite{Delecroix2017enumeration} gives a large family of sets of square-tiled surfaces that have uniform density.

\begin{theorem}[{\cite[Theorem~4.8]{Delecroix2017enumeration}}]\label{thm:U-inv-unif-density}
	Let $\calL$ be an invariant arithmetic orbifold and let $D_\ZZ$ be a density subset of square-tiled surfaces in $\calL$. If $D_\ZZ$ is $U_h(\ZZ)$--invariant or $U_v(\ZZ)$--invariant, then $D_\ZZ$ has uniform density.
\end{theorem}

For the parameter-counting statements below, $\calL$ is a connected component of an Abelian stratum, or the invariant arithmetic suborbifold obtained by the canonical double-cover construction from a connected component of a quadratic stratum with at most simple poles, as in \cite[Theorem~4.23]{Delecroix2017enumeration}. The following parameter count establishes the density hypothesis needed for our application of Theorem~\ref{thm:U-inv-unif-density}.

Fix a separatrix diagram $\Gamma$ as in Section~\ref{subsec:jenkins-strebel}. Define the space of normalized admissible length vectors by
\[
	\Delta_\Gamma=
	\set{\ell\in\RR_{>0}^d\st A_\Gamma \ell=0,\ \sum_{i=1}^d \ell_i=1}.
\]
In the quadratic differential case, when working on the canonical double cover, the definition of $\Delta_\Gamma$ additionally requires that the two lifts of each saddle connection have equal lengths.

Let $\calL^{horiz}_\Gamma\subset\calL$ denote the subset of Jenkins--Strebel differentials whose horizontal separatrix diagram is $\Gamma$. Using the length vector $\ell_\Gamma(X)$ from Section~\ref{subsec:jenkins-strebel}, define the normalized horizontal length map by
\[
	\widehat{\ell}_\Gamma:\calL^{horiz}_\Gamma\longrightarrow\Delta_\Gamma,
	\qquad
	\widehat{\ell}_\Gamma(X)=
	\frac{\ell_\Gamma(X)}{\ell_1(X)+\cdots+\ell_d(X)}.
\]
For unlabeled surfaces we consider the height and length vectors up to simultaneous relabeling by diagram automorphisms. Fix a representative $h$ of an admissible integer height vector. We take $U\subset\Delta_\Gamma$ invariant under the subgroup preserving $h$ and any specified covering data. Thus the condition $\widehat\ell_\Gamma(X)\in U$ is independent of the labeling compatible with $h$. The normalized vector is unchanged by rescaling.

For a Jordan measurable window $U$, let $\calL^{horiz}_{\Gamma,h,U}$ consist of the surfaces in $\calL^{horiz}_\Gamma$ with cylinder heights $h$ and normalized length vector in $U$. Write
\[
	\calL^{horiz}_{\ZZ,\Gamma,h,U}
		=\calL^{horiz}_{\Gamma,h,U}\cap\calL_\ZZ.
\]

The following parameter region describes surfaces with fixed separatrix diagram $\Gamma$, cylinder heights $h$, and area at most one; lattice counting in its dilates will establish the density needed to prove uniform density. For fixed $\Gamma$ and $h$, let $w_j(\ell)$ denote the width of cylinder $j$, given by the sum of the saddle-connection lengths along either of its boundary components. Following the proof of \cite[Theorem~4.23]{Delecroix2017enumeration}, define the bounded parameter polyhedron
\[
 P_{\Gamma,h}=\left\{(\ell,t)\in\RR_{>0}^d\times\RR^m:
 \begin{array}{l}
 A_\Gamma\ell=0,\\
 0\leq t_j<w_j(\ell)\quad(1\leq j\leq m),\\
 \displaystyle\sum_{j=1}^m h_jw_j(\ell)\leq1
 \end{array}\right\}.
\]
The last inequality bounds the total cylinder area by one. In the quadratic differential case, we work on the canonical double cover and additionally require that paired lifts have equal lengths and twists (with compatible twist conventions). Admissible heights must satisfy the same pairing condition.

\begin{lemma}\label{lem:fixed-height-density-existence}
	Let $\Gamma$ be realizable in $\calL$ and let $h$ be an admissible integer vector of cylinder heights. For every Jordan measurable subset $U\subset\Delta_\Gamma$, the set $\calL^{horiz}_{\ZZ,\Gamma,h,U}$ has a density. This density is positive if $U$ is nonempty and open.
\end{lemma}
\begin{proof}
	The proof is essentially identical to the proof of \cite[Theorem~4.23]{Delecroix2017enumeration}, except that we restrict the bounded parameter polyhedron $P_{\Gamma,h}$ to
	\[
		P_{\Gamma,h}(U)=\set{(\ell,t)\in P_{\Gamma,h}\st
		\ell/\textstyle\sum_i\ell_i\in U}.
	\]
	This region is Jordan measurable because $U$ is Jordan measurable. The restriction is preserved by dilation of the length and twist coordinates, with $h$ fixed. The same lattice-counting argument therefore gives an asymptotic $c_{\Gamma,h,U}N^D+o(N^D)$, where $D=\dim_\CC\calL$. Dividing by the total square-tiled-surface counting asymptotic
	\[
		\calN_{\calL_\ZZ}(\calL,N)=c_{\calL}N^D+o(N^D),
	\]
	where $c_{\calL}>0$ is its leading coefficient, proves existence of the density. When $U$ is nonempty and open, the restricted region has positive volume, so the density is positive.
\end{proof}

We can now apply the horocyclic-invariance theorem.
\begin{lemma}\label{lem:separatrix-unif-density}
	Let $\Gamma$ be a separatrix diagram realizable in $\calL$, $h$ an admissible integer vector of heights, and $U\subset\Delta_\Gamma$ a Jordan measurable set of normalized length vectors. Then $\calL^{horiz}_{\ZZ,\Gamma,h,U}$ has uniform density.
\end{lemma}
\begin{proof}
	Existence of the density follows from Lemma~\ref{lem:fixed-height-density-existence}. By Lemma~\ref{lem: U-invariant}, the horizontal horocyclic action preserves the length vector, hence its normalization, so $\calL^{horiz}_{\ZZ,\Gamma,h,U}$ is $U_h(\ZZ)$--invariant. Theorem~\ref{thm:U-inv-unif-density} therefore gives uniform density.
\end{proof}

\subsection{Independence of horizontal and vertical conditions}

Our goal is first to prove the positive-proportion statement for gluing data modulo full Dehn twists, where the square-tiled-surface correspondence applies directly, and then to lift it to isotopy classes of curves on the fixed surface.

We allow a window of normalized saddle-connection lengths in each direction. Write $\calL^{vert}_{\ZZ,\Gamma',h',W}$ for the vertical analogue of $\calL^{horiz}_{\ZZ,\Gamma,h,U}$, defined by a quarter-turn. On a canonical cover we may specify a connected component of the locus with fixed diagram and heights in either direction. The fixed-height count applies to each such component by counting its sheets over the interior of the parameter polyhedron. The horocycle preserves the component, so Lemma~\ref{lem:separatrix-unif-density} also applies. We now restate Theorem~\ref{thm:intro-independence}.

\begin{theorem}\label{thm:independence}
Fix realizable horizontal and vertical diagrams $\Gamma,\Gamma'$, admissible integer height vectors $h,h'$, and open Jordan measurable windows $U\subset\Delta_\Gamma$ and $W\subset\Delta_{\Gamma'}$. Write
\[
  \calH_U=\calL^{horiz}_{\ZZ,\Gamma,h,U},
  \qquad \calV_W=\calL^{vert}_{\ZZ,\Gamma',h',W}.
\]
Then $\calH_U$, $\calV_W$, and $\calH_U\cap\calV_W$ have uniform densities, and
\[
  \delta(\calH_U\cap\calV_W)=\delta(\calH_U)\,\delta(\calV_W).
\]
\end{theorem}

Equip $\Delta_\Gamma$ with the metric induced by the $\ell^\infty$ norm. For $\eta>0$, define the relative inner and outer neighborhoods
\begin{align*}
	U_\eta
	&=\set{x\in U\st
	\operatorname{dist}_{\Delta_\Gamma}(x,\Delta_\Gamma\setminus U)>\eta},\\
	U^\eta
	&=\set{x\in\Delta_\Gamma\st
	\operatorname{dist}_{\Delta_\Gamma}(x,U)<\eta}.
\end{align*}

\begin{figure}[h]
\centering
\def\svgwidth{\textwidth}
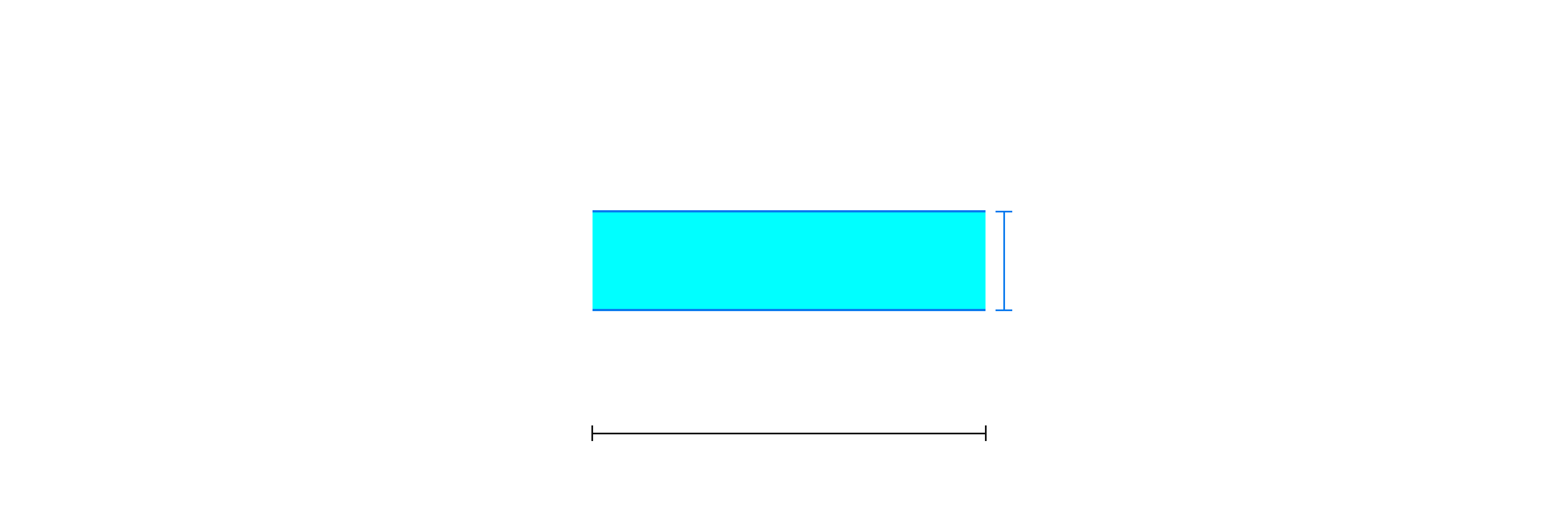
\caption{Schematic picture of horizontal-slice approximations in the fixed period-coordinate box $V=I\times J$.}\label{fig:full-part-period}
\end{figure}

	Work in a sufficiently small period-coordinate chart, restricting to the canonical-cover period subspace in the quadratic-differential case. Let $K$ be a compact subset of the chart and let $V=I\times J$ be a product box with $\overline V\subset K$, where $I$ and $J$ are boxes in the real and imaginary period coordinates, respectively. Fix $\epsilon>0$. In the scaled subset $\epsilon\calL^{horiz}_{\Gamma,h,U}$ the cylinder heights are $\epsilon h$. These heights are preserved when varying the real periods with imaginary periods fixed. Define
	\begin{align*}
		J_{\Full}
		&=\set{y\in J\st I\times\{y\}
			\subset \epsilon\calL^{horiz}_{\Gamma,h,U}\cap V},\\
		J_{\Part}
		&=p_{Im}\parenthesis{\epsilon\calL^{horiz}_{\Gamma,h,U}\cap V}.
	\end{align*}
	In other words, $J_{\Full}$ records the horizontal slices that are entirely contained in $\epsilon\calL^{horiz}_{\Gamma,h,U}$, whereas $J_{\Part}$ records all horizontal slices that meet $\epsilon\calL^{horiz}_{\Gamma,h,U}$. Define
		\begin{align*}
			\Full\of{\epsilon, \calL^{horiz}_{\Gamma,h,U}, V}
			&=
			\bigl(\calL^{horiz}_{\Gamma,h,U} \setminus \tfrac{1}{\epsilon} V\bigr)
			\;\sqcup\;
			\tfrac{1}{\epsilon}\parenthesis{I\times J_{\Full}},\\
			\Part\of{\epsilon, \calL^{horiz}_{\Gamma,h,U}, V}
			&=
			\bigl(\calL^{horiz}_{\Gamma,h,U} \setminus \tfrac{1}{\epsilon} V\bigr)
			\;\sqcup\;
			\tfrac{1}{\epsilon}\parenthesis{I\times J_{\Part}}.
		\end{align*}
	See Figure~\ref{fig:full-part-period}. From the definition, it is clear that
		\begin{equation}\label{eq:full-part-estimate-horiz}
			\epsilon \Full\of{\epsilon,\calL^{horiz}_{\Gamma,h,U},V}\cap V
			\subset \epsilon \calL^{horiz}_{\Gamma,h,U} \cap V
			\subset \epsilon \Part\of{\epsilon,\calL^{horiz}_{\Gamma,h,U},V}\cap V,
		\end{equation}
		and
		\begin{align*}
			\epsilon \Full\of{\epsilon,\calL^{horiz}_{\Gamma,h,U},V} \cap V &=
				I \times J_{\Full},\\
			\epsilon \Part\of{\epsilon,\calL^{horiz}_{\Gamma,h,U},V} \cap V&=
				I \times J_{\Part}.
		\end{align*}
	Denote by $\Full_\ZZ(\param)$ and $\Part_\ZZ(\param)$ the square-tiled surfaces in the corresponding sets. It follows that

	\begin{align}
		\epsilon \Full_\ZZ\of{\epsilon,\calL^{horiz}_{\Gamma,h,U},V} \cap V &=
			(I \cap p_{Re}(\epsilon \calL_\ZZ))
				\times \parenthesis{ J \cap p_{Im}\of{\epsilon \Full_\ZZ\of{\epsilon,\calL^{horiz}_{\Gamma,h,U},V}}},\label{eqn:product-structure-full}\\
		\epsilon \Part_\ZZ\of{\epsilon,\calL^{horiz}_{\Gamma,h,U},V} \cap V &=
			(I \cap p_{Re}(\epsilon \calL_\ZZ))
				\times \parenthesis{ J \cap p_{Im}\of{\epsilon \Part_\ZZ\of{\epsilon,\calL^{horiz}_{\Gamma,h,U},V}}}.\label{eqn:product-structure-part}
	\end{align}

The sets $\Full_\ZZ(\param)$ and $\Part_\ZZ(\param)$ have a product structure in period coordinates. We will use them to estimate the cardinality of $\calL^{horiz}_{\ZZ,\Gamma,h,U}$.

The next lemma controls the variation of normalized lengths along a horizontal slice in period coordinates.
\begin{lemma}\label{lem:period-length-variation}
Let $K$ be a compact subset of a sufficiently small period-coordinate chart, and let $X,Y\in K$ lie in the same horizontal slice, with $X\in\calL^{horiz}_\Gamma$. There is a Lipschitz constant $A_K>0$, depending only on $K$ and the chosen period coordinates, such that
\[
\operatorname{dist}_{\Delta_\Gamma}(\widehat{\ell}_\Gamma(X),\widehat{\ell}_\Gamma(Y))
\leq A_K\norm{p_{Re}(X)-p_{Re}(Y)}.
\]
The horizontal separatrix diagram and cylinder heights are constant along each such slice. The constant $A_K$ is independent of the cylinder heights.
\end{lemma}
\begin{proof}
By \cite[Propositions~4.20 and~4.21]{Delecroix2017enumeration}, the horizontal diagram and heights are constant along the slice. We transport the labeling of the saddle connections along the segment from $X$ to $Y$ in a convex coordinate box. By continuity, the Avila--Gou{\"e}zel--Yoccoz norm is bounded on a relatively compact coordinate box containing $K$ by a constant times the period-coordinate norm \cite[\S 2]{AGY06}. Its definition therefore bounds the logarithmic variation of every horizontal saddle-connection length along the slice, and hence the variation of the normalized length vector, by a constant times the real period-coordinate displacement. The same box gives a common constant $A_K$ for all cylinder heights occurring there.
\end{proof}

\begin{figure}[tbp]
\centering
\def\svgwidth{\textwidth}
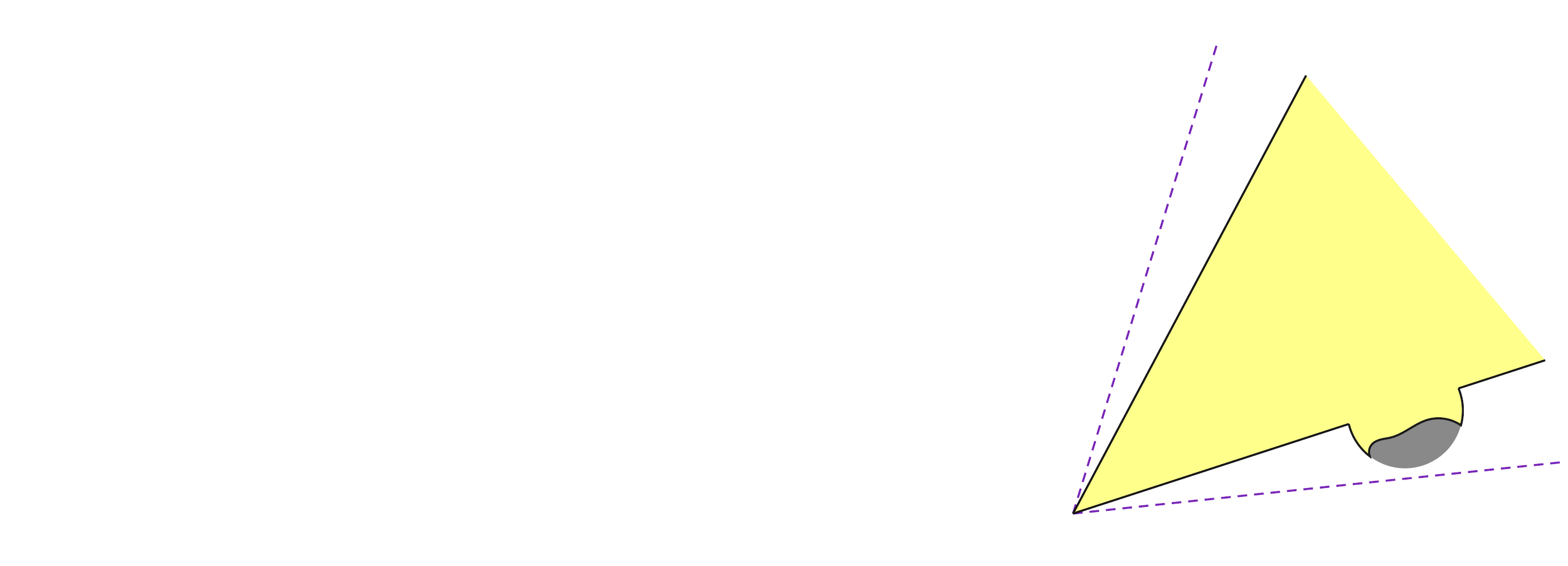
\caption{Schematic of the sandwich in Lemma~\ref{lem:part-and-full}. }
\label{fig:full-part-cone}
\end{figure}

\begin{lemma}\label{lem:part-and-full}
	Let $K$ be a compact subset of a sufficiently small period-coordinate chart as above. There is a constant $C_K>0$ such that, for every $\epsilon>0$ and every product box $V=I\times J$ with $\overline V\subset K$, the radius $\eta=C_K\operatorname{diam}(I)$ satisfies
	\begin{equation}\label{eqn:full-part-squeeze}
		\calL^{horiz}_{\Gamma,h,U_\eta} \subset
		\Full\of{\epsilon, \calL^{horiz}_{\Gamma,h,U}, V}
		\subset \calL^{horiz}_{\Gamma,h,U}
		\subset \Part \of {\epsilon,\calL^{horiz}_{\Gamma,h,U}, V}
		\subset \calL^{horiz}_{\Gamma,h,U^\eta}.
	\end{equation}
\end{lemma}
Figure~\ref{fig:full-part-cone} gives a schematic picture of the sandwich in~\eqref{eqn:full-part-squeeze}.
\begin{proof}
	By Lemma~\ref{lem:period-length-variation}, the separatrix diagram and cylinder heights are preserved along horizontal slices, including the moving height constraint $\epsilon h$ on scaled surfaces, and the normalized length vectors satisfy the stated Lipschitz estimate with constant $A_K$. Since rescaling preserves normalized lengths and $A_K$ is independent of $\epsilon$, the same windows $U_\eta$ and $U^\eta$ work for every $\epsilon>0$. In this squeeze argument, set $C_K=2A_K$.

	Outside $\epsilon^{-1}V$ the approximations agree with the original set. Inside $V$, take $X\in\epsilon\calL^{horiz}_{\Gamma,h,U_\eta}\cap V$. For any $Y$ in the same horizontal slice in $V$, Lemma~\ref{lem:period-length-variation} gives
	\[
		\operatorname{dist}_{\Delta_\Gamma}(\widehat{\ell}_\Gamma(X),\widehat{\ell}_\Gamma(Y))
		\leq A_K \norm{p_{Re}(X)-p_{Re}(Y)}
		\leq\frac{C_K}{2}\operatorname{diam}(I)
		=\frac{\eta}{2}<\eta.
	\]
	By definition of $U_\eta$,
	\[
	\operatorname{dist}_{\Delta_\Gamma}(\widehat{\ell}_\Gamma(X),\Delta_\Gamma\setminus U)>\eta.
	\]
	Thus $\widehat{\ell}_\Gamma(Y)\notin\Delta_\Gamma\setminus U$, so $\widehat{\ell}_\Gamma(Y)\in U$. Hence the slice is full, proving the first containment.

	Conversely, suppose a horizontal slice in $V$ meets $\epsilon\calL^{horiz}_{\Gamma,h,U}$, and choose $X$ in the intersection. For every $Y$ in that slice,
	\[
		\operatorname{dist}_{\Delta_\Gamma}(\widehat{\ell}_\Gamma(Y),U)
		\leq\operatorname{dist}_{\Delta_\Gamma}(\widehat{\ell}_\Gamma(Y),\widehat{\ell}_\Gamma(X))
		\leq A_K\operatorname{diam}(I)=\frac{\eta}{2}<\eta.
	\]
	Hence $\widehat{\ell}_\Gamma(Y)\in U^\eta$, and the last containment follows. The middle containments follow directly from the definitions of $\Full$ and $\Part$.
\end{proof}

We use the following continuity statement as $\eta$ decreases to zero through radii for which the inner and outer windows are Jordan measurable.
\begin{lemma}\label{lem:density-continuity}
\[
\lim_{\eta\to 0}
\delta\bigl(\calL^{horiz}_{\ZZ,\Gamma,h,U-U_{\eta}}\bigr)=0
\quad\text{and}\quad
\lim_{\eta\to 0}
\delta\bigl(\calL^{horiz}_{\ZZ,\Gamma,h,U^{\eta}-U}\bigr)=0.
\]
\end{lemma}
\begin{proof}
By Lemma~\ref{lem:fixed-height-density-existence}, these densities are given by a finite measure absolutely continuous with respect to Lebesgue measure on $\Delta_\Gamma$.

As $\eta\to0$, the set $U-U_{\eta}$ decreases to the empty set, and the set $U^{\eta}-U$ decreases to $\partial U$. Since $U$ is Jordan measurable, $\partial U$ has measure zero. The lemma then follows from continuity from above of this finite measure.
\end{proof}

\begin{proof}[Proof of Theorem~\ref{thm:independence}]
Lemma~\ref{lem:separatrix-unif-density} and its image under a quarter-turn give uniform density in each direction. For a product box $B=I\times J$ and a subset $E\subset\calL_\ZZ$, write
\[
 p_{\epsilon,B}(E)=
 \frac{\#(\epsilon E\cap B)}{\#(\epsilon\calL_\ZZ\cap B)}.
\]
Work in a compact subset $K$ of a period chart and take $\overline B\subset K$ with both $\operatorname{diam}(I)$ and $\operatorname{diam}(J)$ at most $\rho$. Choose $C_K$ large enough for Lemma~\ref{lem:part-and-full} in both directions. Fix $\eta\in(C_K\rho,2C_K\rho)$ so that $U_\eta,U^\eta,W_\eta,W^\eta$ are Jordan measurable. Each of the four distance functions defining these windows has at most countably many level sets of positive measure, so a common choice is possible.

For simplicity, write
\[
\begin{aligned}
 H^-&=\Full_\ZZ\of{\epsilon,\calL^{horiz}_{\Gamma,h,U},B},
 &\qquad H^+&=\Part_\ZZ\of{\epsilon,\calL^{horiz}_{\Gamma,h,U},B},\\
 V^-&=\Full_\ZZ\of{\epsilon,\calL^{vert}_{\Gamma',h',W},B},
 &\qquad V^+&=\Part_\ZZ\of{\epsilon,\calL^{vert}_{\Gamma',h',W},B}.
\end{aligned}
\]
The vertical approximations use complete vertical slices. By monotonicity, \eqref{eqn:full-part-squeeze} holds with the common radius $\eta$ in both directions, giving
\[
 \calH_{U_\eta}\subset H^-\subset\calH_U\subset H^+\subset\calH_{U^\eta},
 \qquad
 \calV_{W_\eta}\subset V^-\subset\calV_W\subset V^+\subset\calV_{W^\eta}.
\]
On the rescaled lattice in $B$, the horizontal approximations select complete rows and the vertical approximations select complete columns. Thus for either sign, at every scale for which the denominator is positive,
\[
 p_{\epsilon,B}(H^\pm\cap V^\pm)
 =p_{\epsilon,B}(H^\pm)\,p_{\epsilon,B}(V^\pm).
\]
Consequently,
\[
\begin{aligned}
 p_{\epsilon,B}(\calH_{U_\eta})\,p_{\epsilon,B}(\calV_{W_\eta})
 &\leq p_{\epsilon,B}(\calH_U\cap\calV_W)\\
 &\leq p_{\epsilon,B}(\calH_{U^\eta})\,p_{\epsilon,B}(\calV_{W^\eta}).
\end{aligned}
\]

Subdivide a fixed product box into finitely many boxes of mesh at most $\rho$. As $\epsilon\to0$, uniform density gives the same two limiting bounds on every subbox and hence on the original box. As $\rho\to0$, both bounds tend to $\delta(\calH_U)\delta(\calV_W)$ by Lemma~\ref{lem:density-continuity}. The result follows by Jordan approximation and \cite[Proposition~4.6]{Delecroix2017enumeration}.
\end{proof}

To pass to arbitrary unions of vertical leaves we first account for the mass of all height vectors. Call a diagram together with its height vector a \emph{type}, distinguishing the connected components described above when working on a cover.

\begin{lemma}\label{lem:type-mass}
The densities of the horizontal types sum to one, and likewise for the vertical types. Explicitly,
\[
 \sum_{\Gamma}\sum_h
 \delta\bigl(\calL^{horiz}_{\ZZ,\Gamma,h,\Delta_\Gamma}\bigr)
 =
 \sum_{\Gamma'}\sum_{h'}
 \delta\bigl(\calL^{vert}_{\ZZ,\Gamma',h',\Delta_{\Gamma'}}\bigr)
 =1.
\]
\end{lemma}
\begin{proof}
For each horizontal diagram $\Gamma$, we divide both sides of \cite[equation~(1.10)]{DGZZ16} by the total volume to obtain
\[
 \sum_h\delta\bigl(\calL^{horiz}_{\ZZ,\Gamma,h,\Delta_\Gamma}\bigr)
 =\delta\bigl(\calL^{horiz}_\Gamma\cap\calL_\ZZ\bigr).
\]
The finitely many horizontal diagrams partition $\calL_\ZZ$, so the right-hand sides sum to one. A quarter-turn gives the vertical identity.
\end{proof}

\begin{corollary}\label{cor:im-independence}
For $\calH_U$ as in Theorem~\ref{thm:independence} and any Im-invariant density subset $\calV_\ZZ$, the sets $\calH_U$, $\calV_\ZZ$ and $\calH_U\cap\calV_\ZZ$ have uniform densities, with
\[
 \delta(\calH_U\cap\calV_\ZZ)=\delta(\calH_U)\,\delta(\calV_\ZZ).
\]
\end{corollary}
\begin{proof}
By \cite[Propositions~4.20 and~4.21]{Delecroix2017enumeration} applied after a quarter-turn, $\calV_\ZZ$ is a union of vertical types. For finite unions, sum the identities in Theorem~\ref{thm:independence} with $W=\Delta_{\Gamma'}$. By Lemma~\ref{lem:type-mass}, the complement of a sufficiently large finite collection of types has arbitrarily small uniform density, so the result extends to arbitrary unions.
\end{proof}

\begin{corollary}\label{cor:product-law}
Among square-tiled surfaces of area at most $N$ in $\calL$, the joint distribution of the horizontal and vertical triples $(\Gamma,h,\widehat\ell)$ and $(\Gamma^\prime,h^\prime,\widehat\ell^\prime)$ converges weakly as $N\to\infty$ to $\mu_{\calL}\otimes\mu_{\calL}$, where
\[
 \mu_{\calL}(\{(\Gamma,h)\}\times U)=\delta(\calL^{horiz}_{\ZZ,\Gamma,h,U}).
\]
\end{corollary}
\begin{proof}
The lattice count in Lemma~\ref{lem:fixed-height-density-existence} defines $\mu_{\calL}$ on each type, and Lemma~\ref{lem:type-mass} gives total mass one. A quarter-turn identifies the two marginal laws. Theorem~\ref{thm:independence} gives convergence to $\mu_{\calL}\otimes\mu_{\calL}$ on products of open Jordan measurable windows of fixed types, which form a convergence-determining class.
\end{proof}

\begin{remark}
The ranked cylinder area fractions studied by Delecroix and Liu \cite[Theorem~1.4]{DL25} are obtained by sorting
\[
 \left(\frac{h_j w_j(\widehat\ell)}{\sum_i h_i w_i(\widehat\ell)}\right)_j
\]
in decreasing order. This map is continuous on each type, so Corollary~\ref{cor:product-law} gives asymptotic independence of the horizontal and vertical area partitions in $\calL$.
\end{remark}

\subsection{Correspondence between square-tiled surfaces and curve counting}
We now relate the square-tiled-surface counts above to the arc systems used in Section~\ref{sec:arc-systems}. The basic correspondence is the following.

\begin{proposition}[{\cite[Proposition~4.1]{Delecroix2023Higher}}]
\label{prop:meander-squaretiled}
	There is a natural one-to-one correspondence between filling connected pairs of transverse multicurves on a surface of genus $g$ and square-tiled surfaces of genus $g$ with unlabeled conical points. The square tiling is given by the graph dual to the graph formed by the union of the two multicurves.
\end{proposition}

Under this correspondence we call the two multicurves horizontal and vertical. The main entries of the dictionary are summarized below.

\begin{center}
\small
\renewcommand{\arraystretch}{1.2}
\begin{tabular}{@{}p{0.43\textwidth}p{0.49\textwidth}@{}}
\hline
\textbf{Curve-counting language} & \textbf{Square-tiled-surface language}\\
\hline
A filling connected transverse pair $(\alpha,\beta)$
& A connected square-tiled surface\\
An intersection point of $\alpha$ and $\beta$
& A square of the dual tiling\\
$\cardinality{\alpha\cap\beta}$
& The number of squares\\
A primitive horizontal/vertical component
& A maximal horizontal/vertical cylinder\\
The weight of a primitive component
& The height of the corresponding cylinder, measured in bands of squares\\
A complementary $2(j+2)$--gon
& A singularity of order $j$; a bigon corresponds to a simple pole\\
The reduced type of $\beta|_{S-\alpha}$
& The horizontal separatrix diagram $\Gamma$\\
The multiplicity of an arc class in $\beta|_{S-\alpha}$
& The length of the corresponding horizontal saddle connection in square-side units\\
The normalized arc-multiplicity vector
& The normalized length vector $\widehat{\ell}_\Gamma$\\
Fractional twists used to glue along $\alpha$
& Horizontal cylinder-twist parameters\\
$\beta$ has exactly one component
& The surface has one vertical band, equivalently one vertical cylinder of height one\\
\hline
\end{tabular}
\end{center}

In our application, the horizontal multicurve is the pants decomposition $\calP$. Cutting the vertical multicurve along $\calP$ gives a balanced arc system on $S-\calP$. Its reduced arc-system type determines the horizontal separatrix diagram $\Gamma$, and the multiplicities of its arc classes determine the horizontal saddle-connection lengths. Consequently, prescribing $\widehat{\ell}_\Gamma\in U$ is equivalent to prescribing that the normalized arc-multiplicity vector belongs to $U$.

For the reduced arc-system types used in Section~\ref{sec:arc-systems}, every arc in $S-\calP$ is essential relative to the boundary components and punctures. Consequently, the pair $(\calP,\beta)$ has no removable bigon. By the bigon criterion it is in minimal position, and hence
\[
	\cardinality{\calP\cap\beta}=\I(\calP,\beta).
\]
Thus, in our application, the number of squares may equivalently be expressed using the geometric intersection number.

For a torus with one cusp or one boundary component, cutting along the single pants curve leaves $k$ parallel seams between its two copies. Choose the zero twist to match the two ends of each seam. The residual twist $r$ then acts on the seams by cyclic shift by $r$ modulo $k$, so the gluing has one component exactly when $\gcd(k,r)=1$. The normalized shape is unique. For each $k$, exactly $\varphi(k)$ of the $k$ residual twists give a simple curve. Since $\sum_{k\leq N}\varphi(k)\sim 3N^2/\pi^2$ and $\sum_{k\leq N}k\sim N^2/2$, the proportion of simple marked residual data tends to $6/\pi^2$. We use this marked count directly for these two torus cases. In higher genus, the criterion $\gcd(k,r)=1$ for the gluing to have a single component does not easily generalize, so we use the square-tiled surface argument below.

Fix a genus $g$ and a generalized partition
\[
	\nu=[(-1)^{\nu_{-1}}0^{\nu_0}1^{\nu_1}\cdots m^{\nu_m}]
	\qquad\text{such that}\qquad
	\sum_{i=-1}^m i\nu_i=4g-4.
\]
Let $\calQ(\nu)$ denote the stratum of meromorphic quadratic differentials with $\nu_i$ zeros of order $i$ for $i\geq1$, $\nu_0$ marked regular points, and $\nu_{-1}$ simple poles. Fix a connected component of this stratum, still denoted $\calQ(\nu)$, and a separatrix diagram $\Gamma$ realizable in it. Let $U\subset\Delta_\Gamma$ be nonempty, open, and Jordan measurable, and fix an admissible integer vector $h$ of horizontal cylinder heights. We use the following counting functions:
	\[
	\calS^{\mathrm{labeled}}_{\nu}(N),\qquad
	\calS^{\mathrm{labeled}}_{k,\nu}(N),\qquad
	\calS^{\mathrm{labeled}}_{\Gamma,h,U,\nu}(N),\qquad
	\calS^{\mathrm{labeled}}_{\Gamma,h,U,k,\nu}(N).
	\]
They count square-tiled surfaces in $\calQ(\nu)$ with labeled zeros, marked regular points, and poles, tiled with at most $2N$ squares, subject to the restrictions indicated by the subscripts: $k$ means that the surface has exactly $k$ vertical bands of squares, while $(\Gamma,U)$ requires horizontal separatrix diagram $\Gamma$ and normalized horizontal length vector in $U$. The additional subscript $h$ fixes the horizontal cylinder-height vector. As usual, these are orbifold counts: a square-tiled surface $X$ is counted with weight $1/\cardinality{\Aut(X)}$. This convention makes the correspondence with lattice points and the identities below exact; see \cite[Convention~3.3]{Delecroix2017enumeration}.

Let $\calL$ be an invariant arithmetic orbifold obtained from $\calQ(\nu)$ by the canonical double-cover construction, and let $P:\calL\to\calQ(\nu)$ be the resulting finite cover. We write $\deg(P)$ for its degree. We make the induced horizontal data explicit. Suppose that $\Gamma$ has $d$ saddle connections and $m$ cylinders. Its lift $\widehat\Gamma$ has two lifts of every saddle connection and every cylinder, and we set
	\[
		\widehat h=(h_1,\ldots,h_m,h_1,\ldots,h_m),
		\qquad
		D_\Gamma:\Delta_\Gamma\longrightarrow\Delta_{\widehat\Gamma},
		\qquad
		D_\Gamma(x)=\frac12(x,x).
	\]
	Within the canonical-cover suborbifold, the normalized admissible length space for $\widehat\Gamma$ is $D_\Gamma(\Delta_\Gamma)$. Thus $\widehat U=D_\Gamma(U)$ is open in that space and $\widehat{\ell}_{\widehat\Gamma}(\widehat X)=D_\Gamma(\widehat{\ell}_\Gamma(X))$. This is the duplication of lengths, twists, and heights described in the proof of \cite[Theorem~4.23, equation~(4.19)]{Delecroix2017enumeration}. Following the convention used there, we suppress the hats and write
	\[
		\calL^{horiz}_{\ZZ,\Gamma,h,U}
		:=\calL^{horiz}_{\ZZ,\widehat\Gamma,\widehat h,\widehat U}.
	\]

In the normalization of \cite{Delecroix2017enumeration}, the squares downstairs have side $1/2$. Each lifts to two squares, which we rescale to unit side length upstairs. Thus at most $2N$ squares downstairs correspond to area at most $4N$ upstairs. Moreover, each band downstairs lifts to two bands upstairs. For a positive integer $j$, let $\calL^{vert}_{\ZZ,j}\subset\calL_\ZZ$ denote the set of square-tiled surfaces with exactly $j$ vertical bands of squares, that is, whose maximal vertical cylinders have total height $j$. Similarly, for a vertical separatrix diagram $\Gamma'$ and an integer vector $h'$ of vertical cylinder heights, let $\calL^{vert}_{\ZZ,\Gamma',h'}$ denote the set of square-tiled surfaces in $\calL_\ZZ$ with vertical separatrix diagram $\Gamma'$ and vertical cylinder-height vector $h'$. Thus, for a fixed positive integer $k$, set
\[
	\calV_\ZZ=\calL^{vert}_{\ZZ,2k}.
\]
In particular, the one-component condition $k=1$ downstairs is represented by $\calL^{vert}_{\ZZ,2}$ on the canonical cover; it does not represent a two-component multicurve downstairs. By \cite[Proposition~4.3]{Delecroix2017enumeration}, we have the counting identities
\begin{align}
	\calS^{\mathrm{labeled}}_{\nu} (N)
	&= \frac{1}{\deg(P)}\calN_{\calL_\ZZ}(\calL,4N), \label{eqn:double-cover-total}\\
	\calS^{\mathrm{labeled}}_{k,\nu} (N)
	&= \frac{1}{\deg(P)}\calN_{\calV_\ZZ}(\calL,4N), \label{eqn:double-cover-k-vertical}\\
		\calS^{\mathrm{labeled}}_{\Gamma,h,U,\nu} (N)
		&= \frac{1}{\deg(P)}\calN_{\calL^{horiz}_{\ZZ,\Gamma,h,U}}(\calL,4N), \label{eqn:double-cover-fixed-horizontal}\\
		\calS^{\mathrm{labeled}}_{\Gamma,h,U,k,\nu} (N)
		&= \frac{1}{\deg(P)}\calN_{\calL^{horiz}_{\ZZ,\Gamma,h,U} \cap \calV_\ZZ}(\calL,4N). \label{eqn:double-cover-fixed-horizontal-vertical}
	\end{align}

The following lemma is a generalization of Lemma~4.27 of \cite{Delecroix2017enumeration}: besides $(\Gamma,h)$, it also fixes the normalized length window $U$. The key input is Corollary~\ref{cor:im-independence}.

\begin{lemma}\label{lem:asymptotic-forgets-decomposition}%
	In the setting above, for every positive integer $k$ we have
	\[
		\lim_{N \to \infty} \frac{\calS^{\mathrm{labeled}}_{\Gamma,h,U,k,\nu}(N)}{\calS^{\mathrm{labeled}}_{\Gamma,h,U,\nu}(N)}
		= \lim_{N \to \infty} \frac{\calS^{\mathrm{labeled}}_{k, \nu}(N)}{\calS^{\mathrm{labeled}}_{\nu}(N)}.
	\]
\end{lemma}
\begin{proof}
	Let $\calV_\ZZ=\calL^{vert}_{\ZZ,2k}$. By \eqref{eqn:double-cover-fixed-horizontal} and \eqref{eqn:double-cover-fixed-horizontal-vertical},
		\[
			\frac{\calS^{\mathrm{labeled}}_{\Gamma,h,U,k,\nu}(N)}
				{\calS^{\mathrm{labeled}}_{\Gamma,h,U,\nu}(N)}
			=
			\frac{\calN_{\calL^{horiz}_{\ZZ,\Gamma,h,U} \cap \calV_\ZZ}(\calL,4N)}
				{\calN_{\calL^{horiz}_{\ZZ,\Gamma,h,U}}(\calL,4N)}.
		\]
	The set $\calV_\ZZ$ is Im-invariant. It decomposes as the finite disjoint union
	\[
		\calL^{vert}_{\ZZ,2k}
		=
		\bigsqcup_{\Gamma'}
		\bigsqcup_{\substack{h'=(h'_1,\ldots,h'_{m(\Gamma')})\\
					 h'_1+\cdots+h'_{m(\Gamma')}=2k}}
		\calL^{vert}_{\ZZ,\Gamma',h'},
	\]
	where $\Gamma'$ ranges over the vertical separatrix diagrams and $h'$ over their admissible positive integer cylinder-height vectors. Each such subset has density by \cite[Theorem~4.23]{Delecroix2017enumeration}. Hence $\calV_\ZZ$ satisfies the hypotheses of Corollary~\ref{cor:im-independence}.

		By Corollary~\ref{cor:im-independence},
		\[
			\delta\parenthesis{
				\calL^{horiz}_{\ZZ,\Gamma,h,U}\cap\calV_\ZZ}
			=
			\delta\parenthesis{\calL^{horiz}_{\ZZ,\Gamma,h,U}}
			\delta\parenthesis{\calV_\ZZ}.
		\]
	Writing this identity using the definition of density gives
	\[
	\lim_{N\to \infty}
		\frac{\calN_{\calL^{horiz}_{\ZZ,\Gamma,h,U} \cap \calV_\ZZ}(\calL,4N)}
			{\calN_{\calL_\ZZ}(\calL,4N)}
	=
	\lim_{N\to \infty}
		\left(
		\frac{\calN_{\calL^{horiz}_{\ZZ,\Gamma,h,U}}(\calL,4N)}
			{\calN_{\calL_\ZZ}(\calL,4N)}
		\right)
		\left(
		\frac{\calN_{\calV_\ZZ}(\calL,4N)}
			{\calN_{\calL_\ZZ}(\calL,4N)}
		\right).
	\]
	Dividing by the limiting ratio
	\[
	\lim_{N\to \infty}
		\frac{\calN_{\calL^{horiz}_{\ZZ,\Gamma,h,U}}(\calL,4N)}
			{\calN_{\calL_\ZZ}(\calL,4N)},
	\]
		which is nonzero by Lemma~\ref{lem:fixed-height-density-existence}, we obtain
	\[
	\lim_{N\to \infty}
		\frac{\calN_{\calL^{horiz}_{\ZZ,\Gamma,h,U} \cap \calV_\ZZ}(\calL,4N)}
			{\calN_{\calL^{horiz}_{\ZZ,\Gamma,h,U}}(\calL,4N)}
	=
	\lim_{N\to \infty}
		\frac{\calN_{\calV_\ZZ}(\calL,4N)}
			{\calN_{\calL_\ZZ}(\calL,4N)}.
	\]
	On the other hand, by \eqref{eqn:double-cover-total} and \eqref{eqn:double-cover-k-vertical}, the right-hand side is
	\[
	\lim_{N\to \infty} \frac{\calS^{\mathrm{labeled}}_{k,\nu}(N)}{\calS^{\mathrm{labeled}}_{\nu}(N)}.
	\]
	The desired equality of limits follows.
\end{proof}

For $k=1$, the limit on the right-hand side is known explicitly. If $d=\dim_\CC\calQ(\nu)$, then
\begin{align*}
	\calS^{\mathrm{labeled}}_{1,\nu}(N)
	&=cyl_1\parenthesis{\calQ(\nu)}\frac{N^d}{2d}+O(N^{d-1}),\\
	\calS^{\mathrm{labeled}}_{\nu}(N)
	&=\Vol_1\parenthesis{\calQ_1(\nu)}\frac{N^d}{2d}+o(N^d),
\end{align*}
where $cyl_1(\calQ(\nu))>0$; see \cite[Theorem~2.5]{Delecroix2017enumeration} and \cite[Theorem~3.1]{Delecroix2023Higher}.

We now express this conclusion directly in curve-counting language. In the application to the unweighted pants decomposition $\calP$, every horizontal component has weight one. Under the dictionary above, the corresponding downstairs cylinder-height vector is therefore $h_{\calP}=(1,\ldots,1)$. Here we take $\Gamma$ to be a diagram arising from the prescribed pants decomposition. Let $\calC_{\Gamma,U}(N)$ be the set of filling connected pairs $(\alpha,\beta)$ of transverse multicurves, considered up to orientation-preserving homeomorphisms respecting the ordered pair, such that
\begin{itemize}
		\item $\alpha$ is an unweighted multicurve of the topological type of
		$\calP$;
		\item the associated quadratic differential belongs to $\calQ(\nu)$;
	\item the balanced arc system $\beta|_{S-\alpha}$ has reduced type $\Gamma$,
	and its normalized multiplicity vector belongs to $U$; and
		\item $\I(\alpha,\beta)\leq 2N$.
\end{itemize}
Equivalently, $\calC_{\Gamma,U}(N)$ counts pairs
\[
	(\text{balanced arc system};\ \text{identification})
\]
up to the natural equivalence of \cite[Section~2.2]{Delecroix2023Higher}; in particular, identifications which differ by a full Dehn twist about a component of $\alpha$ are identified. Thus this is the unmarked DGZZ count, not yet a count of isotopy classes of curves on a fixed surface. Proposition~\ref{prop:meander-squaretiled} gives a correspondence with square-tiled surfaces having unlabeled conical points, whereas the Masur--Veech asymptotic formulas above use labeled zeros, marked regular points, and poles. For orbifold-weighted counts, passing from unlabeled to labeled surfaces multiplies both the numerator and the denominator by
\[
	\prod_{i=-1}^{m}\nu_i!.
\]
This factor depends only on the stratum and therefore cancels in their ratio, exactly as in the proof of \cite[Theorem~2.9]{Delecroix2023Higher}.

To compare orbifold weights with ordinary counts, let $G$ be the finite group of symmetries of $(\Gamma,h_{\calP})$ and $G_0$ the kernel of its action on the length and twist parameters. A symmetry permutes the lengths and changes twist origins by sums of boundary lengths, with twists taken modulo cylinder widths. Its fixed-point conditions are therefore linear in the lengths and twists modulo the widths. In the chosen twist ranges only finitely many multiples of each width can occur, since each change of origin is bounded by the corresponding circumference. A symmetry outside $G_0$ thus fixes a subset of a finite union of proper linear subspaces. Indeed, a symmetry fixing an open set would act trivially on the connected parameter space by analyticity. The exceptional lattice points contribute $O(N^{d-1})$ to either count, even after imposing the one-vertical-band condition. Elsewhere the stabilizer has order $\cardinality{G_0}$, so the same factor relates the two counting conventions in the numerator and denominator. Define
\[
	\calC^{\mathrm{simp}}_{\Gamma,U}(N)
	=\set{(\alpha,\beta)\in\calC_{\Gamma,U}(N)
		\st \beta\text{ has exactly one component}}.
\]

\begin{corollary}\label{thm:meander-count}
	We have
	\[
		\lim_{N\to\infty}
		\frac{\cardinality{\calC^{\mathrm{simp}}_{\Gamma,U}(N)}}
			{\cardinality{\calC_{\Gamma,U}(N)}}
		=
		\frac{cyl_1\parenthesis{\calQ(\nu)}}
			{\Vol_1\parenthesis{\calQ_1(\nu)}}>0.
	\]
	In particular, there exist $p_{\Gamma,U,\nu}>0$ and a threshold $N_{\Gamma,U,\nu}$ such that the ratio on the left is at least $p_{\Gamma,U,\nu}$ for every $N\geq N_{\Gamma,U,\nu}$.
\end{corollary}
\begin{proof}
	By Proposition~\ref{prop:meander-squaretiled}, the orbifold-weighted versions of the two curve counts, after multiplication by the common labeling factor $\prod_{i=-1}^{m}\nu_i!$, agree with $\calS^{\mathrm{labeled}}_{\Gamma,h_{\calP},U,1,\nu}(N)$ and $\calS^{\mathrm{labeled}}_{\Gamma,h_{\calP},U,\nu}(N)$, respectively. The common stabilizer factor cancels in the limiting ratio by the preceding estimate. Lemma~\ref{lem:asymptotic-forgets-decomposition} removes the restrictions $(\Gamma,h_{\calP},U)$ from the orbifold-weighted limiting ratio. The two asymptotic formulas above then give the claimed value and its positivity. Taking $p_{\Gamma,U,\nu}$ to be half of the positive limiting constant gives the last assertion.
\end{proof}

\begin{remark}
The limiting ratio in Corollary~\ref{thm:meander-count} is the relative contribution of square-tiled surfaces with a single vertical band to the Masur--Veech volume of $\calQ_1(\nu)$. See \cite[Theorem~2.9, equation~(2.10)]{Delecroix2023Higher} for more details and the exact value of this proportion.
\end{remark}

\section{Gluing and the fixed-surface count}\label{sec:gluing}
Corollary~\ref{thm:meander-count} shows that a positive proportion of gluings yield a simple curve when gluings are counted up to full Dehn twists about the pants curves. We now lift this result to isotopy classes of curves on the fixed surface $S$, allowing both full and residual twists. For this section, let $\calP=\{\alpha_1,\ldots,\alpha_s\}$ be a short pants decomposition as in Section~\ref{sec:arc-systems}. Let $\ell_i = l(\alpha_i)$ be the lengths of the curves, and let $w_i$ be the width of the corresponding regular annulus. For a balanced arc system, let $k_i$ be the number of endpoints on $\alpha_i$. An identification along $\alpha_i$ is described by a fractional twist of $t_i/k_i$ turns. Write the nonnegative integer $t_i$ as
\begin{equation}\label{eqn:full-and-residual-twists}
	t_i=q_i k_i+r_i,
	\qquad q_i\in\ZZ_{\geq0},
	\qquad 0\leq r_i<k_i.
\end{equation}
The residue $r_i$ records the fractional gluing type, whereas $q_i$ records the full Dehn twists that distinguish isotopy classes on $S$.

Fix a full-dimensional arc-system type $\bA\in\mathfrak A$, with $\mathfrak A$ as defined in Section~\ref{sec:arc-systems}. Recall from Lemma~\ref{lem:admissible-weights} that $K_\bA\subset\RR_{>0}^s$ is the cone of real endpoint vectors satisfying the admissibility inequalities; admissible integer vectors also satisfy the parity conditions. Each such vector determines the arc multiplicities of the corresponding balanced arc system. The alternative returning-arc patterns are treated separately: they may determine different separatrix diagrams and strata. Let $\Gamma_\bA$ and $\calQ(\nu_\bA)$ denote the horizontal separatrix diagram and the stratum component determined by $\bA$ under the dictionary of Section~\ref{sec:square-tiled}, and write\[p_\bA=\frac{cyl_1(\calQ(\nu_\bA))}{\Vol_1(\calQ_1(\nu_\bA))}>0\]for the limiting quotient proportion of Corollary~\ref{thm:meander-count}. By that corollary, $p_\bA$ is the limit of the ratio for every nonempty open Jordan measurable window $U\subset\Delta_{\Gamma_\bA}$; in particular it does not depend on $U$.

The residual data $(k,r)$ record the pants marking. Two choices of marked data give the same unmarked object exactly when a mapping class preserving $(\calP,\bA)$ carries one to the other. As in the quotient count, we use orientation-preserving mapping classes and the same conventions for prescribed ends. This stabilizer induces only finitely many permutations of the residual data. Once every pair of pants and cuff incidence is fixed, the remaining twists act trivially. Thus each unmarked object has at most $D_\bA$ marked representatives, where $D_\bA$ can be bounded in terms of the topology.

For a normalized window $U$, let $M_U(N)$ count marked data in $U$ with $\sum_i k_i\leq N$. Let $Q_U(N)$ count each orbit once if it contains at least one such representative. The saturation of $V$ is a finite union of coordinate permutations of $V$, so it is Jordan measurable. These permutations preserve the cutoff $\sum_i k_i\leq N$. Each orbit counted by $Q_U(N)$ contributes between one and $D_\bA$ representatives to $M_U(N)$. Changing the marking preserves the number of components, so the same bounds hold for the one-component counts, denoted by $\mathrm{simp}$. Thus
\[
 Q_U(N)\leq M_U(N)\leq D_\bA Q_U(N),\qquad
 Q_U^{\mathrm{simp}}(N)\leq M_U^{\mathrm{simp}}(N).
\]
Applying Corollary~\ref{thm:meander-count} to the saturated window yields
\[
 \liminf_{N\to\infty}
 \frac{M_U^{\mathrm{simp}}(N)}{M_U(N)}
 \geq\frac{p_\bA}{D_\bA}.
\]
For the torus with one cusp or one boundary component, Section~\ref{sec:square-tiled} gives the marked proportion directly, so in that case we use $p_\bA=6/\pi^2$ and take the comparison factor $D_\bA=1$. The same comparison applies with radial intervals in place of radial initial segments: the quotient asymptotics for such intervals follow by subtracting their two radial initial-segment asymptotics. We only need this positive lower bound, not equality of the marked and unmarked limits.

Let $U_0\subset\Delta_{\Gamma_\bA}$ be nonempty, open, and Jordan measurable, with positive-volume inverse image in $K_\bA$, and recall that $\widetilde w_i=\Carc+w_i$ (Lemma~\ref{lem:count-arc-systems}). Define $\calF_\bA(L,U_0)$ to be the family of isotopy classes obtained by gluing arc systems using $t_i=q_i k_i+r_i$ twists with the following choices:
\begin{itemize}
\item Choose an admissible endpoint vector $k\in K_\bA\cap\ZZ^s$ whose normalized arc-multiplicity vector lies in $U_0$ and which satisfies
\begin{equation}\label{eqn:interior-multiplicity-cutoff}
\sum_{i=1}^s\widetilde w_i k_i\leq\frac{L}{2}.
\end{equation}
\item Choose residual twists $0\leq r_i<k_i$.
\item Choose a full-twist vector $q\in\ZZ_{\geq0}^s$ satisfying
\begin{equation}\label{eqn:interior-full-twist-cutoff}
\sum_{i=1}^s(q_i+1)k_i\ell_i\leq\frac{L}{2}.
\end{equation}
\end{itemize}

The following theorem proves that, for each fixed metric, as $L\to\infty$, a positive proportion of the classes in $\mathcal F_\bA(L,U_0)$ are simple.

\begin{theorem}\label{thm:combinatorial}
	Let
	\[
	 F(L)=\cardinality{\mathcal F_\bA(L,U_0)},
	 \qquad
	 F^{\mathrm{simp}}(L)=\cardinality{\set{\beta\in\mathcal F_\bA(L,U_0)\st\beta\text{ is simple}}}.
	\]
	For each fixed metric,
	\[
	 \liminf_{L\to\infty}\frac{F^{\mathrm{simp}}(L)}{F(L)}\geq\frac{p_\bA}{D_\bA}>0.
	\]
\end{theorem}
\begin{proof}
	We count the gluings by first fixing the full-twist vector $q$, applying the quotient counting result, and then summing over $q$. For each admissible endpoint vector $k$, there are $k_i$ choices of residual twist $r_i$, so $\prod_i k_i$ choices in total. Let $m_\bA(k)$ be the number of these choices that give a simple closed curve. Full Dehn twists preserve the number of components, so applying any fixed $q$ gives a simple curve exactly when the residual gluing does.

	For $q\in\ZZ_{\geq0}^s$, put
	\[
	 F_q(L)=\sum_k\prod_i k_i,
	 \qquad
	 F_q^{\mathrm{simp}}(L)=\sum_k m_\bA(k),
	\]
	where both sums run over admissible endpoint vectors with normalized arc shape in $U_0$ satisfying
	\[
	 \sum_i\widetilde w_i k_i\leq L/2,
	 \qquad
	 \sum_i(q_i+1)k_i\ell_i\leq L/2.
	\]
	Thus
	\[
	 F(L)=\sum_q F_q(L),
	 \qquad
	 F^{\mathrm{simp}}(L)=\sum_q F_q^{\mathrm{simp}}(L).
	\]

	For each fixed $q$, we claim that Corollary~\ref{thm:meander-count} and the finite marking comparison give
	\[
	 \liminf_{L\to\infty}\frac{F_q^{\mathrm{simp}}(L)}{F_q(L)}
	 \geq\frac{p_\bA}{D_\bA}.
	\]
	To justify applying the corollary to these restrictions, set $x=k/L$ and let $q_\bA(x)$ denote the arc-multiplicity vector given by the formulas in the proof of Lemma~\ref{lem:admissible-weights}, normalized by the sum of its coordinates. The scaled endpoint region is
	\[
	 \left\{x\in K_\bA:q_\bA(x)\in U_0,\quad
	 \sum_i\widetilde w_i x_i\leq\tfrac12,\quad
	 \sum_i(q_i+1)x_i\ell_i\leq\tfrac12\right\}.
	\]
	The region has positive volume and a continuous radial cutoff, so we may approximate it from within by finite disjoint products of normalized shape windows and radial intervals. The quotient comparison applies on each piece. Lattice-point counting for $(k,r)$ with the prescribed parities and $0\leq r_i<k_i$ makes the omitted count arbitrarily small relative to $L^{2s}$ as the approximation improves and $L$ tends to infinity. Summing the comparison over the pieces and passing to the limit proves the claim.

	For a fixed integer $Q\geq0$, there are only finitely many $q$ with $\max_i q_i\leq Q$. Adding the preceding comparisons therefore gives
	\[
	 \liminf_{L\to\infty}
	 \frac{\sum_{\max_i q_i\leq Q}F_q^{\mathrm{simp}}(L)}
	 {\sum_{\max_i q_i\leq Q}F_q(L)}
	 \geq\frac{p_\bA}{D_\bA}.
	\]
	It remains to show that the omitted full twists contribute a vanishing fraction as $Q\to\infty$.

	If $q_i>Q$, condition~\eqref{eqn:interior-full-twist-cutoff} forces
	\[
	 \frac{k_i}{L}<\frac1{2(Q+1)\ell_i}.
	\]
	Thus every omitted gluing has its scaled endpoint vector in a thin strip near a coordinate hyperplane. Let $W_L(k)$ be the number of full-twist vectors allowed by \eqref{eqn:interior-full-twist-cutoff}. Since each coordinate satisfies $q_i\leq L/(2k_i\ell_i)$, we have
	\[
	 W_L(k)\prod_i k_i
	 \leq\prod_i\left(k_i+\frac{L}{2\ell_i}\right)
	 \leq C L^s,
	\]
	where the last inequality follows from \eqref{eqn:interior-multiplicity-cutoff}. The same condition bounds all endpoint coordinates by a constant times $L$, so the number of integer endpoint vectors in the union of these strips is $O(L^s/(Q+1)+L^{s-1})$. Consequently,
	\[
	 \sum_{\max_i q_i>Q}F_q(L)
	 \leq C'\frac{L^{2s}}{Q+1}+O(L^{2s-1}).
	\]
	The constants depend on the fixed metric, but not on $Q$ or $L$.

	Moreover, $F(L)\geq c_0L^{2s}$ for all sufficiently large $L$: take $q=0$ and endpoint vectors in $L$ times a small box of positive volume inside the scaled endpoint region, away from the coordinate hyperplanes. There are order $L^s$ admissible endpoint vectors in this box, and each has order $L^s$ residual-twist choices. Hence
	\[
	 \limsup_{L\to\infty}
	 \frac{\sum_{\max_i q_i>Q}F_q(L)}{F(L)}
	 \leq\frac{C''}{Q+1}.
	\]
	Combining this estimate with the finite-$q$ comparison, for all sufficiently large $Q$ we obtain
	\[
	 \liminf_{L\to\infty}\frac{F^{\mathrm{simp}}(L)}{F(L)}
	 \geq\frac{p_\bA}{D_\bA}\left(1-\frac{C''}{Q+1}\right).
	\]
	Letting $Q\to\infty$ proves the theorem.
\end{proof}

\begin{corollary}\label{cor:fixed-surface-simple-count}
	With the notation of Theorem~\ref{thm:combinatorial}, set $N_L=\left\lceil L/(2\min_i\widetilde w_i)\right\rceil$ and define
	\[
	 P_{\bA,U_0}(\widetilde w,\ell)=\set{x\in K_\bA\st q_\bA(x)\in U_0,\quad \sum_i \widetilde w_i x_i\leq\frac12,\quad x_i\ell_i\leq\frac1{4s}\text{ for all }i}.
	\]
	If $q_\bA^{-1}(U_0)$ meets the projectivized interior of $K_\bA$, then for some $c_\bA>0$ depending only on the parity conditions in Lemma~\ref{lem:admissible-weights},
	\begin{equation}\label{eqn:fixed-surface-final-count}
	 \liminf_{L\to\infty}
	 \frac{\cardinality{\set{\beta\in MC_\bA(L,N_L)\st\beta\text{ is simple}}}}{L^{6g-6+2b+2c}}
	 \geq \frac{c_\bA}{D_\bA(4s)^s}
	 p_\bA
	 \frac{\operatorname{Vol}(P_{\bA,U_0}(\widetilde w,\ell))}{\ell_1\cdots\ell_s}>0.
	\end{equation}
\end{corollary}
\begin{proof}
	Every integer vector $k\in L\cdot P_{\bA,U_0}(\widetilde w,\ell)$ satisfies
	\begin{align*}
		\sum_i \widetilde w_i k_i&\leq \frac{L}{2}, \text{\quad and}\\
		\sum_i k_i &\leq \frac{L}{2\min_j\widetilde w_j} \leq N_L.
	\end{align*}
	 For any residual twists $0\leq r_i<k_i$ and full-twist vector $q$ satisfying \eqref{eqn:interior-full-twist-cutoff}, Lemma~\ref{lem:arc-system-length} gives
	\[
	l(\beta)\leq\sum_i k_i\widetilde w_i+\sum_i(q_i k_i+r_i)\ell_i\leq\sum_i \widetilde w_i k_i+\sum_i(q_i+1)k_i\ell_i\leq L.
	\]
	Thus these curves lie in $MC_\bA(L,N_L)$. Standard lattice-point counting in the bounded Jordan measurable region $P_{\bA,U_0}(\widetilde w,\ell)$, with the admissible parity conditions, gives
	\[
		\cardinality{L\cdot P_{\bA,U_0}(\widetilde w,\ell)\cap\ZZ^s_{\mathrm{adm}}}
		=c_\bA \operatorname{Vol}(P_{\bA,U_0}(\widetilde w,\ell))L^s+o(L^s),
	\]
	where $\ZZ^s_{\mathrm{adm}}$ denotes the admissible parity cosets.

	For each such $k$, there are $\prod_i k_i$ residual-twist vectors. Inside the full-twist region \eqref{eqn:interior-full-twist-cutoff}, take the box
	\[
		0\leq q_i,\qquad q_i+1\leq\frac{L}{2s k_i\ell_i},
		\qquad i=1,\ldots,s.
	\]
	Since $k_i\ell_i\leq L/(4s)$, each upper bound is at least $2$. Using $\lfloor u\rfloor\geq u/2$ for $u\geq2$, this box contains at least $L^s/((4s)^s\prod_i k_i\ell_i)$ integer vectors. Hence the number of retained isotopy classes obtained from each endpoint vector $k$, allowing both full and residual twists, is at least
	\[
		\parenthesis{\prod_{i=1}^s k_i}
		\frac{L^s}{(4s)^s\prod_{i=1}^s k_i\ell_i}
		=
		\frac{L^s}{(4s)^s\ell_1\cdots\ell_s}.
	\]
	The fixed-$q$ comparison in the proof of Theorem~\ref{thm:combinatorial} applies also to this restricted endpoint region and full-twist box: for each fixed $q$, the additional restrictions are linear in $k$, and the omitted full twists obey the same tail bound. The total count in this restricted family is bounded below by a positive multiple of $L^{2s}$ by the preceding estimates, so the same truncation argument applies. It gives the following lower bound for the limit inferior of the proportion of resulting curves that are simple in this family
	\[
		\frac{p_\bA}{D_\bA}.
	\]
	Multiplying the preceding two estimates and using $2s=6g-6+2b+2c$ proves \eqref{eqn:fixed-surface-final-count}.
\end{proof}

We are now ready to prove the main theorem. Let $l$ be a complete smooth Riemannian metric of nonpositive curvature of area one on $S$, with geodesic boundary and cusp ends. Let $\mu_l$ be a short marking (see Lemma~\ref{lem:marking-systole}). Denote by $M(l)=\max_{\gamma\in\mu_l}l(\gamma)$ the size of the marking.
\begin{theorem}
\label{thm:marking-threshold}
	 There is a constant $C>0$ and a finite nondecreasing function $\Phi\colon(0,\infty)\to(0,\infty)$, depending only on the topological type and the prescribed boundary lengths of $S$, such that
	\[
		\calN(S,l,L)\geq C L^{6g-6+2b+2c}
		\qquad\text{for all }L\geq \Phi(M(l)).
	\]
\end{theorem}
\begin{proof}
	Write $t_i=q_i k_i+r_i$, where $0\leq r_i<k_i$. Lemma~\ref{lem:arc-system-length} gives
	\begin{align*}
		l(\beta)
		&\leq
		\underbrace{\Carc\sum_i k_i}_{\text{pants arcs}}
		+\underbrace{\sum_i k_iw_i}_{\text{annulus crossings}}
		+\underbrace{\sum_i t_i\ell_i}_{\text{twisting}}\\
		&\leq \sum_i k_i\widetilde w_i
		       +\sum_i(q_i+1)k_i\ell_i\\
		&= \sum_i k_i( \widetilde w_i + \ell_i)
		       +\sum_i q_i k_i\ell_i
	\end{align*}
	We will split the length budget as follows:
	\[
		\sum_i k_i a_i\leq\frac L2,
		\qquad
		\sum_i q_i k_i\ell_i\leq\frac L2,
		\qquad\text{where}\quad
		a_i = \widetilde w_i+\ell_i.
	\]
	Every such gluing has length at most $L$. For a lower bound, it suffices to retain the full twists satisfying
	\[
		0\leq q_i\leq
		\left\lfloor\frac{\widetilde w_i}{\ell_i}\right\rfloor.
	\]
	These satisfy the twist-budget constraint because
	\[
	\sum_i q_i k_i\ell_i\leq\sum_i k_i\widetilde w_i\leq L/2.
	\]
	Note that these restrictions are independent of $r$. Full twists preserve the number of components, and each residual datum gives exactly $\prod_i(\lfloor\widetilde w_i/\ell_i\rfloor+1)$ retained isotopy classes after applying the allowed full twists, independently of $k$.

	Now fix $M_0>0$ and consider metrics with short marking size $M(l)\leq M_0$. Each transversal crosses its annulus, so $w_i\leq M_0$. Together with $\ell_i\leq\Ccuff$, this places all endpoint coefficients $a_i$ in the compact interval $[\Carc,\Carc+M_0+\Ccuff]$. For a full-dimensional chamber $K_\bA$, write
	\[
		I_\bA(a)=\int_{\substack{x\in K_\bA\\ \sum_i a_i x_i\leq 1/2}}\prod_i x_i\,dx,
	\]
	and let $M^{\mathrm{simp}}_{\bA,a}(L)$ count simple marked residual data $(k,r)$ in this chamber satisfying $\sum_i a_i k_i\allowbreak\leq L/2$. For each fixed $a$, lattice-point counting gives $c_\bA I_\bA(a)L^{2s}+o(L^{2s})$ marked residual data in total, where $c_\bA$ is the admissible lattice density from Corollary~\ref{cor:fixed-surface-simple-count}. Approximating this region by shape windows and radial intervals as in the proof of Theorem~\ref{thm:combinatorial}, the marked proportion bound $p_\bA/D_\bA$ on each piece gives
	\[
		\liminf_{L\to\infty}\frac{M^{\mathrm{simp}}_{\bA,a}(L)}{L^{2s}}
		\geq \frac{c_\bA p_\bA}{D_\bA}I_\bA(a).
	\]

	The weighted volume $I_\bA(a)$ is positive and continuous on the compact coefficient box. Subdivide the box into finitely many coordinatewise brackets $a^-\leq a\leq a^+$ such that $I_\bA(a^+)\geq I_\bA(a^-)/2$ in every full-dimensional chamber. Apply the fixed-coefficient estimate at each upper endpoint $a^+$ and take the maximum of the thresholds over these brackets and the finitely many combinatorial types of pants decompositions and chambers. Above this common threshold, monotonicity of the endpoint regions gives
	\[
		M^{\mathrm{simp}}_{\bA,a}(L)\geq M^{\mathrm{simp}}_{\bA,a^+}(L)
		\geq \frac{c_\bA p_\bA}{2D_\bA}I_\bA(a^+)L^{2s}
		\geq \frac{c_\bA p_\bA}{4D_\bA}I_\bA(a)L^{2s}.
	\]
	The threshold depends on $M_0$, while the minimum of $c_\bA p_\bA/(4D_\bA)$ over these combinatorial types is positive and depends only on the topology.

	The chamber interiors cover the region of positive endpoint vectors up to sets of measure zero, and
	\[
		\int_{\substack{x_i\geq0\\
		\sum_i a_i x_i\leq1/2}}
		\prod_i x_i\,dx
		=\frac{1}{2^{2s}(2s)!\prod_i a_i^2}.
	\]
	Multiplying by the number of retained full twists therefore gives, above the common threshold,
	\begin{align*}
		\calN(S,l,L)
		&\geq cL^{2s}\prod_i
		\frac{\lfloor\widetilde w_i/\ell_i\rfloor+1}
		     {a_i^2}\\
		&\geq cL^{2s}\prod_i
		\frac{\widetilde w_i}{\ell_i a_i^2}\\
		&\geq
		\frac{cL^{2s}}{(1+\Ccuff/\Carc)^{2s}
		\prod_i\widetilde w_i\ell_i}.
	\end{align*}
	Here we used
	\[
	a_i\leq(1+\Ccuff/\Carc)\widetilde w_i,
	\]
	where the factor $1+\Ccuff/\Carc$ depends only on the fixed topological and boundary data. Since
	\[
	\widetilde w_i\ell_i\leq\Carc\Ccuff+1\]
	 by the annulus area bound, this is at least $CL^{2s}$ with $C>0$ independent of $M_0$. Choose a common threshold for each positive integer bound on $M(l)$. Taking successive maxima of these thresholds defines a finite nondecreasing function $\Phi$ with the asserted property.

\end{proof}

By Lemma~\ref{lem:marking-systole}, we have $M(l)\leq \frac{2}{\sys(l)}+\Cthree$. Since $\Phi$ is nondecreasing and $\sigma\mapsto 2/\sigma+\Cthree$ is decreasing, the function
\[
	f(\sigma)=\max\left\{1,\ \Phi\left(\frac{2}{\sigma}+\Cthree\right)\right\}
\]
is finite, nonincreasing, and takes values in $[1,\infty)$. It gives the threshold in terms of the systole asserted in Theorem~\ref{thm:main}, with the constant $C$ of Theorem~\ref{thm:marking-threshold}. The closed locally CAT(0) case then follows from the reduction after Lemma~\ref{lem:closed-metric-comparison}.

\bibliographystyle{amsalpha}
\bibliography{references}

\end{document}